\documentclass[11pt]{amsart}
\usepackage[utf8]{inputenc}
\usepackage[T1]{fontenc}
\usepackage{amsmath,amssymb,amsthm,mathrsfs}
\usepackage{booktabs,array}
\usepackage[margin=2.6cm]{geometry}
\usepackage{xcolor}
\usepackage[colorlinks=true,linkcolor=blue!60!black,citecolor=green!40!black,urlcolor=blue!60!black]{hyperref}

\newtheorem{theorem}{Theorem}[section]
\newtheorem{lemma}[theorem]{Lemma}
\newtheorem{proposition}[theorem]{Proposition}
\newtheorem{corollary}[theorem]{Corollary}
\newtheorem*{mainthm}{Main Theorem}
\theoremstyle{definition}
\newtheorem{definition}[theorem]{Definition}
\newtheorem{remark}[theorem]{Remark}

\newcommand{\QQ}{\mathbb{Q}}
\newcommand{\ZZ}{\mathbb{Z}}
\newcommand{\FF}{\mathbb{F}}
\newcommand{\pp}{\mathfrak{p}}
\newcommand{\qq}{\mathfrak{q}}
\newcommand{\PP}{\mathfrak{P}}
\newcommand{\Cl}{\mathrm{Cl}}
\newcommand{\rk}{\mathrm{rk}_2}
\newcommand{\Gal}{\mathrm{Gal}}
\newcommand{\Frob}{\mathrm{Frob}_\ell}
\newcommand{\N}{\mathrm{N}}
\newcommand{\leg}[2]{\left(\frac{#1}{#2}\right)}
\newcommand{\legf}[2]{\left(\frac{#1}{#2}\right)_4}
\newcommand{\nrs}[2]{\left(\frac{#1}{#2}\right)}
\newcommand{\sq}[1]{\sqrt{#1}}
\newcommand{\eps}{\varepsilon}

\title[The 2-class group of some imaginary multiquadratic fields]{The 2-class group of certain families of imaginary multiquadratic number fields}
\author{M. M. Chems-Eddin and H. El Mamry}

\address{Mohamed Mahmoud CHEMS-EDDIN: Department of Mathematics, Faculty of Sciences Dhar El Mahraz, Sidi Mohamed Ben Abdellah University, Fez, Morocco}
\email{2m.chemseddin@gmail.com}
\address{Hamza EL MAMRY: Department of Mathematics, Faculty of Sciences Dhar El Mahraz, Sidi Mohamed Ben Abdellah University, Fez, Morocco}
\email{Hamza.elmamry@usmba.ac.ma}

\subjclass[2010]{11R27, 11R11, 11R20, 11R04, 11R29, 11R23}
\keywords{Unit group, multiquadratic number fields, unit index, Iwasawa theory, 2-class group, ambiguous class number formula}

\begin{document}

\begin{abstract}
Let $p\equiv 3$ or $5\pmod 8$ be a prime number, $k=\QQ(\sq{-1},\sq2,\sq p)=\QQ(\zeta_8,\sq p)$ and let $\ell\neq p$ be an odd prime number. We determine the $2$-rank of the $2$-class group of the imaginary multiquadratic field $K=k(\sq\ell)$ of degree $16$, which is the first layer of the cyclotomic $\ZZ_2$-extension of $\QQ(\sq{-1},\sq p,\sq\ell)$. Since the class number of $k$ is odd, Chevalley's ambiguous class number formula reduces the problem to the explicit determination of a fundamental system of units of $k$ and to the evaluation of quadratic norm residue symbols of these units at the primes of $k$ above $\ell$. We prove that $\rk\Cl(K)\in\{5,6,7\}$ if $\ell$ splits completely in $k$, and $\rk\Cl(K)\in\{1,2,3\}$ otherwise, with explicit criteria in terms of quadratic and biquadratic residue symbols. As an application, we characterize the fields $\QQ(\zeta_8,\sq p,\sq d)$, $d$ an odd squarefree integer, whose $2$-class group is cyclic.
\end{abstract}

\maketitle
\tableofcontents

%======================================================================
\section{Introduction}
%======================================================================

Let $F$ be a number field and $\Cl_2(F)$ its $2$-class group, that is, the $2$-Sylow subgroup of its ideal class group. For quadratic fields the $2$-rank of $\Cl_2(F)$ has been known since Gauss: by genus theory it equals $t-1$, where $t$ is the number of primes ramified in $F/\QQ$ (counting the infinite one suitably). As soon as the degree grows, the situation becomes much more delicate. In a relative quadratic extension $F/F_0$, the genus formula of Chevalley still gives the number of ambiguous classes, but it now involves the index of the units of $F_0$ which are norms from $F$. Hence the $2$-rank of $\Cl_2(F)$ depends on the arithmetic of the unit group of the base field, and the computation of unit groups of multiquadratic fields is a classical and difficult problem (Kuroda, Kubota, Wada, Azizi, Benjamin--Lemmermeyer--Snyder \cite{Az99,BLS07,Ku50}).

A family of fields that has attracted considerable attention in recent years is that of the fields $L_{n,d}=\QQ(\zeta_{2^n},\sq d)$, $d$ a squarefree integer. They are the layers of the cyclotomic $\ZZ_2$-extension of the imaginary biquadratic field $\QQ(\sq{-1},\sq d)$, and their $2$-class groups encode information about the Iwasawa module of this $\ZZ_2$-extension. The $2$-rank of $\Cl_2(L_{n,d})$ was studied in \cite{CE-large}, the fields $L_{3,d}=\QQ(\zeta_8,\sq d)$ whose $2$-class group is of type $(2,4)$ or $(2,2,2)$ were determined in \cite{ACZ-Carolin}, the $2$-class groups along the whole cyclotomic tower of imaginary biquadratic fields were investigated in \cite{CE-Muller}, and the unit groups and $2$-class field towers of several related multiquadratic fields of degree $8$ and $16$ were computed in \cite{CZA-towers,CE-units,AzChZe21}. In parallel, the stability of $2$-class groups in cyclotomic $\ZZ_2$-extensions (Greenberg's conjecture \cite{Gr76}) of real biquadratic fields was studied in \cite{CE-Greenberg1,CE-EM-Greenberg2}.

\subsection*{Motivation}
The natural next step is to add one more quadratic generator, that is, to consider the imaginary multiquadratic fields
\[
K=\QQ(\sq{-1},\sq2,\sq p,\sq d)=\QQ(\zeta_8,\sq p,\sq d)
\]
of degree $16$. Such a field $K$ is the first layer of the cyclotomic $\ZZ_2$-extension of the imaginary triquadratic field $F=\QQ(\sq{-1},\sq p,\sq d)$. Studying $\Cl_2(K)$ directly is out of reach of the classical methods: the unit group of a field of degree $16$ is very hard to determine, and the class number formula of Kuroda involves $15$ quadratic subfields together with an unknown unit index. The main observation of this paper is that, when $p\equiv 3$ or $5\pmod 8$, the field
\[
k=\QQ(\sq{-1},\sq2,\sq p)=\QQ(\zeta_8,\sq p)
\]
has odd class number. Viewing $K=k(\sq d)$ as a quadratic extension of $k$, Chevalley's ambiguous class number formula then gives the $2$-rank of $\Cl_2(K)$ \emph{without any knowledge of the unit group of $K$}: one only needs
\begin{enumerate}
\item the number $t_d$ of primes of $k$ ramified in $K$;
\item an explicit fundamental system of units of $k$, a field of degree $8$ only;
\item the values of the quadratic norm residue symbols of these units at the primes of $k$ dividing $d$.
\end{enumerate}
Step (2) is carried out in Lemma~\ref{lem:units}, where the case $p=3$ (for which $k=\QQ(\zeta_{24})$ has $24$ roots of unity) is treated separately. Step (3) leads to beautiful and explicit criteria involving the biquadratic residue symbols $\legf{2}{\ell}$, $\legf{\ell}{2}$, $\legf{p}{\ell}$, $\legf{\ell}{p}$, the quartic symbols of the fundamental units $\eps_2$, $\eps_p$, $\eps_{2p}$ modulo primes above $\ell$, and Scholz's reciprocity law.

There are at least three reasons for which the $2$-rank of $\Cl_2(K)$ is of interest.
\begin{itemize}
\item \emph{Iwasawa theory.} The $2$-class groups of the layers of a $\ZZ_2$-extension are, from some layer on, quotients of the Iwasawa module $X_\infty=\varprojlim \Cl_2(F_n)$ \cite{Iw73}. Thus the $2$-rank of the first layer $K=F_1$ is a first and necessary step towards the structure of $X_\infty$ for the fields $F=\QQ(\sq{-1},\sq p,\sq d)$, in the spirit of \cite{CE-Muller,CE-Greenberg1,CE-EM-Greenberg2}.
\item \emph{Class field towers.} By the Golod--Shafarevich inequality, a large $2$-rank forces an infinite $2$-class field tower. Our results show that, for $d$ prime, the $2$-rank of $\Cl_2(K)$ is always at most $7$, so that the Golod--Shafarevich criterion never applies in this case, whereas it does apply as soon as $d$ has enough prime divisors (Corollary~\ref{cor:tower}).
\item \emph{Cyclicity.} The fields with cyclic $2$-class group are the starting point of most capitulation and class field tower problems. We give the complete list of fields $K$ with cyclic $2$-class group (Corollary~\ref{cor:cyclic}); in particular $\Cl_2(K)$ is never trivial.
\end{itemize}

\subsection*{Main results}
Throughout, $p\equiv3$ or $5\pmod 8$ is prime and $\ell\neq p$ is an odd prime. We say that $\ell$ is of \emph{type A} if $\ell\equiv1\pmod 8$ and $\leg p\ell=1$, i.e. if $\ell$ splits completely in $k$, and of \emph{type B} otherwise. Our main result can be summarized as follows (see Theorems~\ref{thm:A5}, \ref{thm:A3}, \ref{thm:B5} and \ref{thm:B3} for the precise statements).

\begin{mainthm}
Let $K=\QQ(\sq{-1},\sq2,\sq p,\sq\ell)$.
\begin{enumerate}
\item If $\ell$ is of type A, then $\rk\Cl(K)\in\{5,6,7\}$, and the three values occur.
\item If $\ell$ is of type B, then $\rk\Cl(K)\in\{1,2,3\}$, and the three values occur.
\end{enumerate}
In each case the exact value is given by explicit conditions on $\ell\bmod 16$ and on quadratic and biquadratic residue symbols.
\end{mainthm}

In this paper we restrict ourselves to the case where $d=\ell$ is a prime number; the general machinery (Proposition~\ref{prop:td} and the ambiguous class number formula) is nevertheless valid for any odd squarefree $d$ coprime to $p$, and we use it in Section~\ref{sec:app} to obtain consequences for composite $d$.

\subsection*{Outline}
Section~\ref{sec:prelim} collects the tools: a result of Azizi on unit groups of fields containing $\sq{-1}$, Kuroda's class number formula, the ambiguous class number formula and the quadratic norm residue symbols. In Section~\ref{sec:units} we count the ramified primes and determine a fundamental system of units of $k$. Section~\ref{sec:rank} contains the computation of the $2$-rank, split according to the type of $\ell$ and to $p\bmod 8$, together with numerical tables. Section~\ref{sec:app} gives some applications.

\subsection*{Notations}
Throughout this paper we use the following notations. Let $F$ be a number field.
\begin{itemize}
\item[$\star$] $E_F$: the unit group of $F$, and $W_F$ its group of roots of unity;
\item[$\star$] $\mathcal{O}_F$: the ring of algebraic integers of $F$;
\item[$\star$] $\Cl(F)$, $\Cl_2(F)$: the class group and the $2$-class group of $F$;
\item[$\star$] $q(F)=(E_F:\prod_i E_{F_i})$: the unit index of $F$, if $F$ is multiquadratic, where the $F_i$ are the quadratic subfields of $F$;
\item[$\star$] $h(F)$, $h_2(F)$: the class number and the $2$-class number of $F$;
\item[$\star$] $F^{(n)}$: the $n$-th Hilbert $2$-class field of $F$;
\item[$\star$] $h_2(d)$: the $2$-class number of the quadratic field $\QQ(\sq d)$;
\item[$\star$] $\eps_d$: the fundamental unit of the real quadratic field $\QQ(\sq d)$, and $\N(\eps_d)$ its norm in $\QQ(\sq d)/\QQ$;
\item[$\star$] $\leg{\cdot}{\cdot}$: the Legendre (or Kronecker) symbol, and $\legf{\cdot}{\cdot}$ the biquadratic residue symbol;
\item[$\star$] $\nrs{\alpha,d}{\pp}$: the quadratic norm residue symbol over $k$;
\item[$\star$] FSU: fundamental system of units;
\item[$\star$] $F_\infty$: the cyclotomic $\ZZ_2$-extension of $F$, and $A(F_\infty)$ the $2$-Iwasawa module of $F_\infty/F$;
\item[$\star$] $k=\QQ(\sq{-1},\sq2,\sq p)$, $k^+=\QQ(\sq 2,\sq p)$ its maximal real subfield, and $K=k(\sq d)$;
\item[$\star$] $\FF_{\ell^\alpha}$: the finite field with $\ell^\alpha$ elements, $\ell$ a prime number;
\item[$\star$] $\rk\Cl(F)=\dim_{\FF_2}\big(\Cl_2(F)/\Cl_2(F)^2\big)$: the $2$-rank of $\Cl_2(F)$;
\item[$\star$] for an element $\tau\in\Gal(k/\QQ)$ we write $\tau=\tau_{(\alpha,\beta,\gamma)}$ with $(\alpha,\beta,\gamma)\in\{0,1\}^3$, where $\alpha=1$ (resp. $\beta=1$, $\gamma=1$) if and only if $\tau$ moves $i=\sq{-1}$ (resp. $\sq2$, $\sq p$). The fixed fields are:
\end{itemize}
\begin{center}
\renewcommand{\arraystretch}{1.3}
\begin{tabular}{c|cccc}
$\tau$ & $\tau_{(0,0,0)}$ & $\tau_{(1,0,0)}$ & $\tau_{(0,1,0)}$ & $\tau_{(0,0,1)}$ \\ \hline
$k^\tau$ & $k$ & $\QQ(\sq2,\sq p)$ & $\QQ(\sq{-1},\sq p)$ & $\QQ(\sq{-1},\sq2)$ \\[1mm]
$\tau$ & $\tau_{(1,1,0)}$ & $\tau_{(1,0,1)}$ & $\tau_{(0,1,1)}$ & $\tau_{(1,1,1)}$\\ \hline
$k^\tau$ & $\QQ(\sq{-2},\sq p)$ & $\QQ(\sq2,\sq{-p})$ & $\QQ(\sq{-1},\sq{2p})$ & $\QQ(\sq{-2},\sq{-p})$
\end{tabular}
\end{center}

%======================================================================
\section{Prerequisites and useful lemmas}\label{sec:prelim}
%======================================================================

\begin{lemma}[{\cite[Proposition 2]{Az99}}]\label{lem:azizi}
Let $F$ be a real number field, $L=F(i)$ a quadratic extension of $F$, $n\geq 2$ an integer and $\zeta_{2^n}$ a primitive $2^n$-th root of unity. Then
\[
\zeta_{2^n}=\tfrac12(\mu_n+\lambda_n i),\quad\text{where}\quad
\mu_n=\sqrt{2+\mu_{n-1}},\ \lambda_n=\sqrt{2-\mu_{n-1}},\ \mu_2=0,\ \lambda_2=2,\ \mu_3=\lambda_3=\sq2.
\]
Let $n_0$ be the greatest integer such that $\zeta_{2^{n_0}}\in L$, $\{\eps_1,\dots,\eps_r\}$ a fundamental system of units of $F$ and $\eps$ a unit of $F$ such that $(2+\mu_{n_0})\eps$ is a square in $F$ (if such a unit exists). Then a fundamental system of units of $L$ is given by one of the following:
\begin{enumerate}
\item $\{\eps_1,\dots,\eps_{r-1},\sqrt{\zeta_{2^{n_0}}\eps}\}$ if $\eps$ exists; in this case $\eps=\eps_1^{j_1}\cdots\eps_{r-1}^{j_{r-1}}\eps_r$, where $j_i\in\{0,1\}$;
\item $\{\eps_1,\dots,\eps_r\}$ otherwise.
\end{enumerate}
\end{lemma}

\begin{lemma}[{\cite{Ku50}, see also \cite{BLS07}}]\label{lem:kuroda}
Let $k$ be a multiquadratic number field of degree $2^n$, with $n\geq2$, and $k_1,\dots,k_s$ the $s=2^n-1$ quadratic subfields of $k$. Then
\[
h(k)=\frac{1}{2^v}\,q(k)\prod_{i=1}^s h(k_i),
\quad\text{where}\quad
v=\begin{cases} n(2^{n-1}-1) & \text{if $k$ is real},\\ (n-1)(2^{n-2}-1)+2^{n-1}-1 & \text{if $k$ is imaginary}.\end{cases}
\]
\end{lemma}

\subsection{The ambiguous class number formula}\label{subsec:ambiguous}
Let $K=k(\sq d)$ with $k=\QQ(\sq{-1},\sq2,\sq p)$, $p\equiv3$ or $5\pmod8$ a prime number and $d>1$ an odd squarefree integer relatively prime to $p$. Put $\Gamma=\Gal(K/k)=\langle\sigma\rangle$. Since $h_2(k)=1$ (cf. \cite[Theorem 4.5]{LQ} and Remark~\ref{rem:h2k} below), the norm map $\N_{K/k}:\Cl_2(K)\to\Cl_2(k)=1$ is trivial, and $1+\sigma=j\circ\N_{K/k}$ (with $j$ the lift of ideal classes). Hence $\Cl_2(K)^\Gamma=\Cl_2(K)[2]$ is the subgroup of classes of order at most $2$, and Chevalley's formula (cf. \cite[Th\'eor\`eme 4.1]{Gr73})
\[
|\Cl(K)^\Gamma|=\frac{h(k)\,2^{t_d-1}}{(E_k:E_k\cap \N_{K/k}(K^\times))},
\]
where $t_d$ is the number of finite and infinite places of $k$ ramified in $K$, gives
\begin{equation}\label{eq:rank}
\rk\Cl(K)=t_d-1-e_d,\qquad\text{where}\quad (E_k:E_k\cap \N_{K/k}(K^\times))=2^{e_d}.
\end{equation}
Since $E_k/E_k^2\simeq(\ZZ/2\ZZ)^4$ ($k$ is totally imaginary of degree $8$, so $E_k$ has rank $3$ and a cyclic torsion subgroup of even order), we always have $0\leq e_d\leq 4$.

Now we introduce a very useful tool that enables us to compute $e_d$ (see Lemma~\ref{lem:norm} below).

\subsection{Quadratic norm residue symbols}
Let us recall the definition and some properties of quadratic norm residue symbols. Let $k$ be a number field and $\beta\in k^\times$ not a square. Let $\mathfrak f$ be the conductor of $k(\sq\beta)/k$. For any prime $\pp$ of $k$ (finite or infinite), we denote by $\mathfrak f_\pp$ the largest power of $\pp$ dividing $\mathfrak f$. Let $\alpha\in k^\times$; by the approximation theorem there exists $\alpha_0\in k$ such that
\[
\alpha_0\equiv\alpha\pmod{\mathfrak f_\pp}\quad\text{and}\quad \alpha_0\equiv1\pmod{\mathfrak f\mathfrak f_\pp^{-1}}.
\]
If $(\alpha_0)=\pp^m\mathfrak P$ with $m\in\ZZ$ and $(\mathfrak P,\pp)=1$ ($m=0$ if $\pp$ is infinite), set
$\nrs{\alpha,k(\sq\beta)}{\pp}=\nrs{k(\sq\beta)}{\mathfrak P}$, where $\nrs{k(\sq\beta)}{\mathfrak P}$ is the Artin map applied to $\mathfrak P$. For $\alpha\in k^\times$ and a prime $\pp$ of $k$, the quadratic norm residue symbol is defined by
\[
\nrs{\alpha,\beta}{\pp}=\frac{\nrs{\alpha,k(\sq\beta)}{\pp}(\sq\beta)}{\sq\beta}\in\{\pm1\}.
\]
If the prime $\pp$ is unramified in $k(\sq\beta)/k$, we set $\nrs{\beta}{\pp}=\dfrac{\nrs{k(\sq\beta)}{\pp}(\sq\beta)}{\sq\beta}\in\{\pm1\}$.
The quadratic norm residue symbol satisfies the following properties that we shall use later.
\begin{enumerate}
\item[a)] $\nrs{\alpha_1\alpha_2,\beta}{\pp}=\nrs{\alpha_1,\beta}{\pp}\nrs{\alpha_2,\beta}{\pp}$.
\item[b)] $\nrs{\alpha,\beta}{\pp}=\nrs{\beta,\alpha}{\pp}$.
\item[c)] If $\pp$ is unramified in $k(\sq\beta)/k$ and $v_\pp(\alpha)=e$, then $\nrs{\alpha,\beta}{\pp}=\nrs{\beta}{\pp}^e$.
\item[d)] If $\pp$ is unramified in $k(\sq\beta)/k$ and does not appear in the decomposition of $(\alpha)$, then $\nrs{\alpha,\beta}{\pp}=1$.
\item[e)] $\prod_{\pp\in Pl}\nrs{\alpha,\beta}{\pp}=1$, where $Pl$ is the set of all finite and infinite primes of $k$.
\item[f)] Let $k_1$ be a finite extension of $k$, $\alpha\in k_1^\times$ and $\beta\in k^\times$. Denote by $\pp$ a prime ideal of $k$ and by $\PP$ a prime ideal of $k_1$ above $\pp$. Then
$\displaystyle\prod_{\PP\mid\pp}\nrs{\alpha,\beta}{\PP}=\nrs{\N_{k_1/k}(\alpha),\beta}{\pp}$.
\end{enumerate}

The relevance of the symbol just introduced is highlighted by the following lemma.

\begin{lemma}[{\cite[Lemma 2]{AzMo01}}]\label{lem:norm}
Let $k$ be a number field, $d$ a positive squarefree integer and $\alpha\in k^\times$ such that the ideal $\alpha\mathcal O_k$ is the norm of a fractional ideal of $k(\sq d)$. Then $\alpha$ is a norm in $k(\sq d)/k$ if and only if $\nrs{\alpha,d}{\pp}=1$ for all primes $\pp$ of $k$ ramified in $k(\sq d)$.
\end{lemma}

\begin{remark}\label{rem:units-norm}
In our setting the condition ``$\alpha\mathcal O_k$ is the norm of a fractional ideal of $k(\sq d)$'' is always satisfied when $\alpha$ is a unit, since then $\alpha\mathcal O_k=\mathcal O_k=\N_{K/k}(\mathcal O_K)$. Consequently, if $\pp_1,\dots,\pp_{t_d}$ are the primes of $k$ ramified in $K$, the map
\[
\phi_d: E_k\longrightarrow\{\pm1\}^{t_d},\qquad u\longmapsto\Big(\nrs{u,d}{\pp_1},\dots,\nrs{u,d}{\pp_{t_d}}\Big)
\]
is a group homomorphism with kernel $E_k\cap\N_{K/k}(K^\times)$. Therefore
\[
e_d=\dim_{\FF_2}\phi_d(E_k),
\]
and $\phi_d(E_k)$ is generated by the images of the elements of any FSU of $k$ together with a generator of $W_k$.
\end{remark}

Now we recall an important ingredient that describes how a prime number splits in an extension. For more information, the reader can consult \cite[Chapter 3]{Ja96}. Let $\ell$ be a rational prime unramified in $k/\QQ$, and let $G=\Gal(k/\QQ)$. The Frobenius automorphism $\Frob\in G$ is the unique element characterized by
\[
\Frob(x)\equiv x^\ell\pmod\pp,\qquad\forall x\in\mathcal O_k,
\]
where $\pp$ is a prime ideal of $k$ above $\ell$. Since $k/\QQ$ is abelian, this automorphism does not depend on the choice of $\pp$, and the decomposition group of $\pp$ is $D(\pp/\ell)=\langle\Frob\rangle$. Consequently, the number of prime ideals of $k$ lying above $\ell$ is
\[
g_\ell=[G:D(\pp/\ell)]=\frac{8}{\mathrm{ord}(\Frob)}.
\]
In our setting $G\simeq(\ZZ/2\ZZ)^3$, so the Frobenius automorphism has order $1$ or $2$. Thus $\ell$ splits completely in $k$ if and only if $\Frob=1$, in which case $g_\ell=8$; otherwise $g_\ell=4$.

%======================================================================
\section{The ramified primes and the unit group of $k$}\label{sec:units}
%======================================================================

The next proposition gives $t_d$ explicitly.

\begin{proposition}\label{prop:td}
Let $d>1$ be an odd squarefree integer coprime with $p$. Let $n_d$ be the number of prime divisors of $d$ and
$m_d=\#\{\ell \text{ prime}: \ell\mid d,\ \ell\equiv1\pmod8 \text{ and } \leg p\ell=1\}$. Then
\[
t_d=4n_d+4m_d.
\]
\end{proposition}

\begin{proof}
A place of $k$ can ramify in $K=k(\sq d)$ only if it is infinite or divides $2d$. Since $k$ is totally imaginary, no infinite place ramifies. Since $i\in k$, we have $K=k(\sq d)=k(\sq{-d})$, and one of $\pm d$ is congruent to $1$ modulo $4$ ($d$ is odd), so $2$ is unramified in $K/k$. Let $\ell\mid d$. Then $\ell$ is odd and $\ell\neq p$, hence $\ell$ is unramified in $k/\QQ$, so $v_\pp(d)=1$ for every $\pp\mid\ell$, and every such $\pp$ ramifies in $K$. Therefore $t_d=\sum_{\ell\mid d}g_\ell$, where $g_\ell$ is the number of primes of $k$ above $\ell$. As every element of $\Gal(k/\QQ)\simeq(\ZZ/2\ZZ)^3$ has order at most $2$, the Frobenius of $\ell$ has order $1$ or $2$, and $g_\ell=8/\mathrm{ord}(\Frob)\in\{4,8\}$ (cf. \cite[Chapter 3]{Ja96}). Moreover $g_\ell=8$ if and only if $\ell$ splits in $\QQ(\sq{-1})$, $\QQ(\sq2)$ and $\QQ(\sq p)$, i.e. if and only if $\ell\equiv1\pmod8$ and $\leg p\ell=1$. Hence $t_d=4n_d+4m_d$.
\end{proof}

The following lemma provides a FSU of $k$.

\begin{lemma}\label{lem:units}
Let $p$ be a prime number.
\begin{enumerate}
\item If $p\equiv5\pmod8$, then $W_k=\langle\zeta_8\rangle$ and
$E_k=\langle\zeta_8,\ \eps_2,\ \eps_p,\ \eta\rangle$, where $\eta=\sqrt{\eps_2\eps_p\eps_{2p}}\in k^+$.
\item If $p\equiv3\pmod8$, then $\sqrt{\eps_p},\sqrt{\eps_{2p}}\in k^+$, there is a unit $\theta\in k$ such that
\[
\theta^2=\zeta_8\,\eps_2\sqrt{\eps_p}\sqrt{\eps_{2p}}
\qquad\big(\text{equivalently } \theta=\sqrt[4]{\zeta_8^2\eps_2^2\eps_p\eps_{2p}}\big),
\]
and
\[
E_k=\langle\zeta,\ \sqrt{\eps_p},\ \sqrt{\eps_{2p}},\ \theta\rangle,
\qquad\text{with}\quad
\zeta=\begin{cases}\zeta_8 & \text{if } p>3,\\ \zeta_{24} & \text{if } p=3.\end{cases}
\]
\item In particular, for $p=3$ we have $k=\QQ(\zeta_{24})$, $W_k=\langle\zeta_{24}\rangle$, and with $\zeta=\zeta_{24}$, $\zeta_8=\zeta^3$, $\sq2=\zeta^3+\zeta^{-3}$, $\sq3=\zeta^2+\zeta^{-2}$, one can take
\[
\sqrt{\eps_3}=\frac{\sq2+\sq6}{2},\qquad \sqrt{\eps_6}=\sq2+\sq3,\qquad
\theta=1+\zeta+\zeta^2+\zeta^3=\frac{1-\zeta^4}{1-\zeta}.
\]
\end{enumerate}
\end{lemma}

\begin{proof}
\emph{Roots of unity.} The field $k$ contains $\zeta_8=(1+i)/\sq2$. Every subfield of $k$ is an elementary abelian $2$-extension of $\QQ$. Since $\Gal(\QQ(\zeta_{16})/\QQ)\simeq\ZZ/2\ZZ\times\ZZ/4\ZZ$, we get $\zeta_{16}\notin k$. If $q$ is an odd prime with $\zeta_q\in k$, then $\QQ(\zeta_q)/\QQ$, being cyclic of degree $q-1$, must have degree $2$, so $q=3$; moreover $\zeta_9\notin k$ since $\QQ(\zeta_9)/\QQ$ is cyclic of degree $6$. Finally $\zeta_3\in k$ if and only if $\sq{-3}\in k$, i.e. if and only if $p=3$. Hence $W_k=\langle\zeta_8\rangle$ if $p>3$, and $W_k=\langle\zeta_{24}\rangle$ if $p=3$; in the latter case $k=\QQ(\zeta_{24})$, since $\QQ(\zeta_{24})\subseteq k$ and both fields have degree $8$. In all cases the greatest integer $n_0$ with $\zeta_{2^{n_0}}\in k$ is $n_0=3$, so that $2+\mu_{n_0}=2+\sq2$ in Lemma~\ref{lem:azizi}. Note also the identity
\begin{equation}\label{eq:zeta8}
(1+\zeta_8)^2=\zeta_8(\zeta_8^{-1}+2+\zeta_8)=\zeta_8(2+\sq2),
\end{equation}
which shows that, for $\eps\in E_{k^+}$, the element $(2+\sq2)\eps$ is a square in $k$ if and only if $\zeta_8\eps$ is a square in $k$; moreover, by Hasse's theorem, $Q_k=(E_k:W_kE_{k^+})\in\{1,2\}$, and $Q_k=2$ exactly when such an $\eps$ exists. Since the odd part of $W_k$ consists of squares, the description of Lemma~\ref{lem:azizi} remains valid with $W_k$ in place of $\langle\zeta_{2^{n_0}}\rangle$.

\medskip
\emph{The case $p\equiv5\pmod 8$.} Since $\N(\eps_2)=\N(\eps_p)=\N(\eps_{2p})=-1$, the field $k^+=\QQ(\sq2,\sq p)$ is a Kuroda field (cf. \cite[Definition 3.1 and Lemma 3.2]{MoMo05}), $\eta=\sqrt{\eps_2\eps_p\eps_{2p}}\in k^+$ and $E_{k^+}=\langle-1,\eps_2,\eps_p,\eta\rangle$. Suppose that $(2+\sq2)\eps=\chi^2$ for some $\chi\in k^+$ and some unit $\eps\in E_{k^+}$. Applying $\N=\N_{k^+/\QQ(\sq p)}$ we get $\N(\chi)^2=\N(2+\sq2)\N(\eps)=2\N(\eps)$ with $\N(\eps)\in E_{\QQ(\sq p)}$. Hence $(2)=(\N(\chi))^2$ as ideals of $\QQ(\sq p)$. This is impossible, because $2$ is inert in $\QQ(\sq p)$ for $p\equiv5\pmod 8$. Thus no such $\eps$ exists, and by Lemma~\ref{lem:azizi}(2) we obtain $E_k=\langle\zeta_8\rangle E_{k^+}=\langle\zeta_8,\eps_2,\eps_p,\eta\rangle$.

\medskip
\emph{The case $p\equiv3\pmod 8$ (including $p=3$).} We proceed in four steps.

\smallskip
\noindent\textbf{Step 1: the unit group of $k^+$.} Here $\N(\eps_p)=\N(\eps_{2p})=1$, and $2\eps_p=u^2$, $2\eps_{2p}=w^2$ with $u\in\QQ(\sq p)$ and $w\in\QQ(\sq{2p})$ (cf. \cite[Lemma 6]{BS25}). Thus $\sqrt{\eps_p}=u/\sq2$ and $\sqrt{\eps_{2p}}=w/\sq2$ belong to $k^+$, and
\[
E_{k^+}=\langle-1,\ \eps_2,\ \sqrt{\eps_p},\ \sqrt{\eps_{2p}}\rangle
\]
(cf. \cite[Lemma 6]{BS25}). We shall need the norms of $u$ and $w$. Write $u=a+b\sq p$; since $u^2=2\eps_p$ and $\N(\eps_p)=1$, we have $\N(u)=a^2-pb^2=\pm2$. The sign $+$ is impossible, because it would give $a^2\equiv2\pmod p$, whereas $\leg2p=-1$. Hence $\N(u)=-2$. Similarly, writing $w=a+b\sq{2p}$ we have $a^2-2pb^2=\pm2$, so $a=2a'$ is even and $2a'^2-pb^2=\pm1$; the sign $+$ would give $\leg2p=1$, which is false. Hence $\N(w)=-2$. For $p=3$ one has $u=1+\sq3$, $w=2+\sq6$, which gives the explicit square roots stated in item (3).

\smallskip
\noindent\textbf{Step 2: the unit index $q(k)$ forces $Q_k=2$.} The quadratic subfields of $k$ are $\QQ(\sq m)$ with $m\in\{-1,2,p,-2,-p,2p,-2p\}$. Their $2$-class numbers are (cf. \cite[Corollaries 18.4, 18.5 and 18.6]{CoHu88}):
\[
h_2(-1)=h_2(2)=h_2(p)=h_2(-2)=h_2(-p)=h_2(2p)=1,\qquad h_2(-2p)=2.
\]
(For $p=3$: $h(-1)=h(2)=h(3)=h(-2)=h(-3)=h(6)=1$ and $h(-6)=2$.) The product of the unit groups of the quadratic subfields is
\[
\textstyle\prod_i E_{k_i}=W'\cdot\langle\eps_2,\eps_p,\eps_{2p}\rangle,
\qquad W'=\begin{cases}\langle i\rangle & \text{if } p>3,\\ \langle i,\zeta_6\rangle=\langle\zeta_{12}\rangle &\text{if } p=3,\end{cases}
\]
and in both cases $(W_k:W')=2$. If $Q_k=1$, then $E_k=W_k\langle\eps_2,\sqrt{\eps_p},\sqrt{\eps_{2p}}\rangle$, so
$q(k)=(W_k:W')\cdot 2\cdot2=2^3$. In this case Lemma~\ref{lem:kuroda} (with $n=3$, $v=5$) gives
\[
h(k)=\frac{2^3\cdot h(-1)h(2)h(p)h(-2)h(-p)h(2p)h(-2p)}{2^5},
\]
whose $2$-adic valuation is $3+1-5=-1$, which is absurd since $h(k)$ is an integer. Therefore $Q_k=2$: there exists $\eps\in E_{k^+}$ such that $\zeta_8\eps$ is a square in $k$ (equivalently, by \eqref{eq:zeta8}, $(2+\sq2)\eps$ is a square in $k$). In particular $q(k)=2^4$ and $h_2(k)=1$.

\smallskip
\noindent\textbf{Step 3: identification of $\eps$.} Modulo $E_{k^+}^2$ and up to sign we can write $\eps=\eps_2^a\sqrt{\eps_p}^{\,b}\sqrt{\eps_{2p}}^{\,c}$ with $a,b,c\in\{0,1\}$, and we have
\[
\zeta_8\,\eps_2^a\sqrt{\eps_p}^{\,b}\sqrt{\eps_{2p}}^{\,c}=\pm\theta^2
\]
for some $\theta\in E_k$. Since $-1=\zeta_8^4$, replacing $\theta$ by $\zeta_8^2\theta$ if necessary we may assume the sign is $+$. For $\tau\in G$, applying the norm $\N_{k/k^\tau}=1+\tau$ we see that $\N_{k/k^\tau}(\zeta_8\eps_2^a\sqrt{\eps_p}^{\,b}\sqrt{\eps_{2p}}^{\,c})=\N_{k/k^\tau}(\theta)^2$ must be a square in $k^\tau$. Using $\zeta_8=(1+i)/\sq2$, $\sqrt{\eps_p}=u/\sq2$, $\sqrt{\eps_{2p}}=w/\sq2$ and $\N(u)=\N(w)=-2$, $\N(\eps_2)=-1$, one obtains the following norms:
\begin{center}
\renewcommand{\arraystretch}{1.35}
\begin{tabular}{c|c|cccc}
$\tau$ & $k^\tau$ & $\N(\zeta_8)$ & $\N(\eps_2)$ & $\N(\sqrt{\eps_p})$ & $\N(\sqrt{\eps_{2p}})$\\ \hline
$\tau_{(1,0,1)}$ & $\QQ(\sq2,\sq{-p})$ & $1$ & $\eps_2^2$ & $-1$ & $-1$\\
$\tau_{(0,1,0)}$ & $\QQ(\sq{-1},\sq{p})$ & $-i$ & $-1$ & $-\eps_p$ & $1$\\
$\tau_{(1,1,0)}$ & $\QQ(\sq{-2},\sq{p})$ & $-1$ & $-1$ & $-\eps_p$ & $1$
\end{tabular}
\end{center}
For instance, $\tau_{(1,0,1)}$ fixes $\sq2$ and moves $\sq p$ and $\sq{2p}$, so $\N(\sqrt{\eps_p})=uu'/2=\N(u)/2=-1$; and $\tau_{(0,1,0)}$ moves $\sq2$ and fixes $\sq p$, so $\N(\sqrt{\eps_p})=\frac{u}{\sq2}\cdot\frac{u}{-\sq2}=-\eps_p$ and $\N(\zeta_8)=\zeta_8\cdot(-\zeta_8)=-i$.
\begin{itemize}
\item[(i)] With $\tau=\tau_{(1,0,1)}$: $(-1)^{b+c}\eps_2^{2a}$ is a square in $\QQ(\sq2,\sq{-p})$. Since $\sq{-1}\notin\QQ(\sq2,\sq{-p})$, we get $b=c$.
\item[(ii)] With $\tau=\tau_{(0,1,0)}$: $(-i)(-1)^a(-\eps_p)^b$ is a square in $\QQ(i,\sq p)$. If $b=0$, then $\pm i$ would be a square in $\QQ(i,\sq p)$, i.e. $\zeta_8\in\QQ(i,\sq p)$, which is false since $\sq2\notin\QQ(i,\sq p)$. Hence $b=1$, and by (i) $c=1$.
\item[(iii)] With $\tau=\tau_{(1,1,0)}$ and $b=c=1$: $(-1)(-1)^a(-\eps_p)=(-1)^{a}\eps_p$ is a square in $\QQ(\sq{-2},\sq p)$. Since $-\eps_p=\big(u/\sq{-2}\big)^2$ is a square there while $-1$ is not, we get $a=1$.
\end{itemize}
Consequently $\eps\equiv\eps_2\sqrt{\eps_p}\sqrt{\eps_{2p}}\pmod{E_{k^+}^2}$, and there is $\theta\in E_k$ with
$\theta^2=\zeta_8\eps_2\sqrt{\eps_p}\sqrt{\eps_{2p}}$ (for a suitable choice of the signs of the square roots).

\smallskip
\noindent\textbf{Step 4: conclusion.} By Lemma~\ref{lem:azizi}(1), with $W_k$ as torsion part,
\[
E_k=W_k\cdot\langle\sqrt{\eps_p},\sqrt{\eps_{2p}},\theta\rangle=\langle\zeta,\sqrt{\eps_p},\sqrt{\eps_{2p}},\theta\rangle,
\]
the unit $\eps_2=\theta^2\zeta_8^{-1}\sqrt{\eps_p}^{-1}\sqrt{\eps_{2p}}^{-1}$ being redundant. This proves item (2).

\smallskip
\noindent\textbf{The case $p=3$.} Here $k=\QQ(\zeta_{24})$ and $W_k=\langle\zeta_{24}\rangle$, as shown above. In this case the existence of $\theta$ can also be seen directly. First, Hasse's unit index of $\QQ(\zeta_n)$ equals $2$ when $n$ is not a prime power \cite[Corollary 4.13]{Wa97}, so $Q_k=2$. Secondly, with $\zeta=\zeta_{24}$ we have $\zeta^3=\zeta_8$, $(\zeta^3+\zeta^{-3})^2=2+\zeta^6+\zeta^{-6}=2$ and $(\zeta^2+\zeta^{-2})^2=2+\zeta^4+\zeta^{-4}=3$, so $\sq2=\zeta^3+\zeta^{-3}$ and $\sq3=\zeta^2+\zeta^{-2}$. Moreover $\eps_3=2+\sq3$, $\eps_6=5+2\sq6$, and one checks that $\big(\frac{\sq2+\sq6}{2}\big)^2=2+\sq3$ and $(\sq2+\sq3)^2=5+2\sq6$. A direct computation in $\ZZ[\zeta]$ (which we also verified with PARI/GP \cite{PARI}) gives
\[
(1+\zeta+\zeta^2+\zeta^3)^2=\zeta^3\,(1+\sq2)\,\frac{\sq2+\sq6}{2}\,(\sq2+\sq3)=\zeta_8\,\eps_2\sqrt{\eps_3}\sqrt{\eps_6}.
\]
Note that $\theta=1+\zeta+\zeta^2+\zeta^3=(1-\zeta^4)/(1-\zeta)$ is a cyclotomic unit, $1-\zeta$ and $1-\zeta^4=1-\zeta_6$ being both units of $\QQ(\zeta_{24})$. Hence
\[
E_{\QQ(\zeta_{24})}=\Big\langle\zeta_{24},\ \tfrac{\sq2+\sq6}{2},\ \sq2+\sq3,\ 1+\zeta_{24}+\zeta_{24}^2+\zeta_{24}^3\Big\rangle,
\]
which is item (3). This completes the proof.
\end{proof}

\begin{remark}\label{rem:h2k}
Lemma~\ref{lem:units} together with Kuroda's formula recovers the fact that $h_2(k)=1$. For $p\equiv3\pmod8$ this was obtained in Step 2. For $p\equiv5\pmod 8$ we have $q(k)=(\langle\zeta_8\rangle:\langle i\rangle)\cdot(\langle\eps_2,\eps_p,\eta\rangle:\langle\eps_2,\eps_p,\eps_{2p}\rangle)=2^2$ and $h_2(-1)=h_2(2)=h_2(p)=h_2(-2)=1$, $h_2(-p)=h_2(2p)=h_2(-2p)=2$ \cite{CoHu88}, so $h_2(k)=2^{-5}\cdot2^2\cdot2^3=1$.
\end{remark}

%======================================================================
\section{The rank of the 2-class group of $K$}\label{sec:rank}
%======================================================================

\begin{definition}
A prime divisor $\ell$ of $d$ is said to be of \emph{type A} if $\ell\equiv1\pmod8$ and $\leg p\ell=1$. If not, it is of \emph{type B}.
\end{definition}

In what follows we give the explicit $2$-rank of $\Cl_2(K)$ in the case where $d=\ell$ is a prime number. By \eqref{eq:rank} and Proposition~\ref{prop:td}, $\rk\Cl(K)=7-e_\ell$ if $\ell$ is of type A and $\rk\Cl(K)=3-e_\ell$ if $\ell$ is of type B. By Remark~\ref{rem:units-norm}, $e_\ell$ is the dimension of the subgroup of $\{\pm1\}^{t_\ell}$ generated by the vectors of symbols of a set of generators of $E_k$. We denote by $\mathbf 1=(1,\dots,1)$ and $-\mathbf 1=(-1,\dots,-1)$ the constant vectors.

\subsection{The prime is of type A with $p\equiv5\pmod 8$}
Let $p\equiv5\pmod8$ and $\ell\equiv1\pmod8$ be primes with $\leg p\ell=1$, $k=\QQ(i,\sq2,\sq p)$ and $K=k(\sq\ell)$. Then $\ell$ splits completely in $\QQ(i)$, $\QQ(\sq2)$, $\QQ(\sq p)$, hence in $k$. There are $8$ primes $\pp\mid\ell$, all of degree $1$, and $t_\ell=8$ (cf. Proposition~\ref{prop:td}).

Since $p\equiv5\pmod8$, $\N(\eps_2)=\N(\eps_p)=\N(\eps_{2p})=-1$, so $\QQ(\sq2,\sq p)$ is a Kuroda field (cf. \cite[Definition 3.1 and Lemma 3.2]{MoMo05}) and $\eta:=\sqrt{\eps_2\eps_p\eps_{2p}}\in k^+$. Then according to Lemma~\ref{lem:units} a fundamental system of units of $k$ in this case is $E_k=\langle\zeta_8,\eps_2,\eps_p,\eta\rangle$.

Write $G=\Gal(k/\QQ)\simeq(\ZZ/2\ZZ)^3$ with $\tau=\tau_{(\alpha,\beta,\gamma)}\in G$. Fix a prime $\pp_0$ of $k$ above $\ell$; the eight primes above $\ell$ are $\pp_\tau=\tau\pp_0$.

\begin{lemma}\label{lem:local}
Let $F\subset k$ be a quadratic subfield of $k$, $u\in E_F$, $\pp\mid\ell$ a prime of $k$ and $\pp'=\pp\cap F$. Then
\[
\nrs{u,\ell}{\pp}=\nrs{u,\ell}{\pp'}=\nrs{u}{\pp'}.
\]
\end{lemma}

\begin{proof}
As $\ell$ splits completely in $k$, we have $k_\pp=\QQ_\ell=F_{\pp'}$ (local fields). The first two symbols are defined locally, and their values depend only on the images of $u$ and $\ell$ in these completions; hence they coincide. Since $\ell\nmid2$, $v_{\pp'}(u)=0$ and $v_{\pp'}(\ell)=1$, the last symbol equals the Legendre symbol $\nrs{u}{\pp'}$ (cf. \cite[p.~336]{Ne99}).
\end{proof}

\begin{lemma}\label{lem:quadsymbA}
For $F=\QQ(\sq m)$, $m\in\{2,p,2p\}$, and $\pp\mid\ell$ in $F$ with $\ell$ of type A:
\begin{gather*}
\nrs{\zeta_8,\ell}{\pp}=(-1)^{\frac{\ell-1}8},\qquad
\nrs{\eps_2,\ell}{\pp}=\legf2\ell\legf\ell2,\\
\nrs{\eps_p,\ell}{\pp}=\legf p\ell\legf\ell p,\qquad
\nrs{\eps_{2p},\ell}{\pp}=\legf{2p}\ell\legf{\ell}{2p}.
\end{gather*}
Moreover the values of these symbols do not depend on $\pp$ (because $\N(\eps_m)=-1$ and $\leg{-1}\ell=1$).
\end{lemma}

\begin{proof}
For $\eps_2$ and $\eps_p$ see \cite[Lemme 4.2(i)]{MoMo05} and \cite[Proposition 5.8]{Le00} (Scholz's reciprocity law for $\eps_p$). For $\zeta_8$ see \cite[Proof of Lemma 4.6]{ACZ21}. For $m=2p$ we have $\N(\eps_{2p})=-1$ and $\leg2\ell=\leg p\ell=1$, which is the case (ii-b) of \cite[Lemme 4.2]{MoMo05}; it also follows from the fact that $\eta^2=\eps_2\eps_p\eps_{2p}$ is a square in $k$, which gives $\nrs{\eps_{2p},\ell}{\pp}=\nrs{\eps_2,\ell}{\pp}\nrs{\eps_p,\ell}{\pp}$.
\end{proof}

\begin{lemma}[Norms of $\eta$]\label{lem:normeta}
Let $\tau=\tau_{(\alpha,\beta,\gamma)}\in G$ with $(\beta,\gamma)\neq(0,0)$, and $k^\tau$ its fixed field. Then $\N_{k/k^\tau}(\eta)=\eta\,\tau(\eta)=\pm\eps_{m(\tau)}$ with $m(\tau)=p$, $2$ or $2p$ according to whether $(\beta,\gamma)=(1,0)$, $(0,1)$ or $(1,1)$. For $(\beta,\gamma)=(0,0)$, $\tau(\eta)=\eta$. We sum up these computations in Table~\ref{tab:eta}.
\begin{table}[ht]
\centering
\renewcommand{\arraystretch}{1.3}
\begin{tabular}{cccc}
\toprule
$(\beta,\gamma)$ & $\tau$ moves & $(\eta\,\tau\eta)^2$ & $\eta\,\tau(\eta)$\\ \midrule
$(1,0)$ & $\sq2,\ \sq{2p}$ & $(-1)\,\eps_p^2\,(-1)=\eps_p^2$ & $\pm\eps_p$\\
$(0,1)$ & $\sq p,\ \sq{2p}$ & $\eps_2^2\,(-1)(-1)=\eps_2^2$ & $\pm\eps_2$\\
$(1,1)$ & $\sq2,\ \sq p$ & $(-1)(-1)\,\eps_{2p}^2$ & $\pm\eps_{2p}$\\
$(0,0)$ & (none) & $\tau$ trivial or complex conjugation & $\eta^2$ ($\eta$ is real)\\ \bottomrule
\end{tabular}
\caption{Values of $\eta\,\tau(\eta)$, when $\tau\in G$ and $p\equiv5\pmod 8$.}\label{tab:eta}
\end{table}
\end{lemma}

\begin{proof}
We have $(\eta\,\tau\eta)^2=\prod_{m\in\{2,p,2p\}}\eps_m\tau(\eps_m)$, and $\eps_m\tau(\eps_m)=\N(\eps_m)=-1$ if $\tau$ moves $\sq m$, and $=\eps_m^2$ otherwise. For $(\beta,\gamma)=(1,0)$ we get $(-1)\eps_p^2(-1)=\eps_p^2$. Similarly for the others.
\end{proof}

\begin{lemma}\label{lem:symbA5}
Let $\pp_0$ be a prime ideal of $k$ above $\ell$ and $\pp=\tau\pp_0$ where $\tau=\tau_{(\alpha,\beta,\gamma)}\in G$. Then the symbols $\nrs{u,\ell}{\pp}$ of the elements of the fundamental system are:
\begin{center}
\renewcommand{\arraystretch}{1.4}
\begin{tabular}{c|cccc}
$u$ & $\zeta_8$ & $\eps_2$ & $\eps_p$ & $\eta$\\ \hline
$\nrs{u,\ell}{\pp}$ & $C$ & $A$ & $B$ & $\sigma\cdot A^\gamma\cdot B^\beta$
\end{tabular}
\end{center}
where
\[
\sigma=\nrs{\eta,\ell}{\pp_0}\in\{\pm1\},\quad A=\legf2\ell\legf\ell2,\quad B=\legf p\ell\legf\ell p\quad\text{and}\quad C=\legf\ell2=(-1)^{\frac{\ell-1}8}.
\]
Moreover:
\begin{enumerate}
\item If $(A,B)\neq(1,1)$, then exactly four of the eight primes have $\nrs{\eta,\ell}{\pp}=-1$.
\item If $A=B=1$, then $\nrs{\eta,\ell}{\pp}=\sigma$ for all eight primes, and
\[
\sigma=\legf{\eps_2}{\pp}\legf{\eps_p}{\pp}\legf{\eps_{2p}}{\pp},\qquad\text{with}\quad \legf{\eps_m}{\pp}:=\eps_m^{(\ell-1)/4}\bmod\pp\in\{\pm1\},
\]
independent of $\pp$.
\end{enumerate}
\end{lemma}

\begin{proof}
Let $\pp$ be a prime ideal of $k$ above $\ell$. The first three columns are given by Lemma~\ref{lem:quadsymbA}. For $\eta$, we apply property f) of the norm residue symbol to the quadratic extension $k/k^\tau$: the primes of $k$ above $\qq=\pp\cap k^\tau$ are exactly $\pp$ and $\tau\pp$, so
\[
\nrs{\eta,\ell}{\pp}\nrs{\eta,\ell}{\tau\pp}=\nrs{\N_{k/k^\tau}(\eta),\ell}{\qq}=\nrs{\pm\eps_{m(\tau)},\ell}{\qq}=\nrs{\eps_{m(\tau)},\ell}{\qq}
\]
(Lemma~\ref{lem:normeta} and $\nrs{\pm1,\ell}{\qq}=1$). If $(\beta,\gamma)\neq(0,0)$, then by Lemma~\ref{lem:quadsymbA}
\[
\nrs{\eta,\ell}{\pp}\nrs{\eta,\ell}{\tau\pp}=\begin{cases}B & (\beta,\gamma)=(1,0),\\ A & (\beta,\gamma)=(0,1),\\ AB & (\beta,\gamma)=(1,1).\end{cases}
\]
For $(\beta,\gamma)=(0,0)$ and $\tau\neq\mathrm{id}$, $\tau$ is the complex conjugation, and as $\eta$ is real the two symbols coincide. These relations give $\nrs{\eta,\ell}{\pp_\tau}=\sigma A^\gamma B^\beta$. In order to get more information about the signs of the symbols of $\eta$, consider the character
\[
\chi:G\longrightarrow\{\pm1\},\qquad \tau\longmapsto A^\gamma B^\beta.
\]
Notice that $\chi$ is trivial if and only if $(A,B)=(1,1)$. Hence if $(A,B)\neq(1,1)$ the kernel of $\chi$ is a subgroup of index $2$, so it has $4$ elements, and $\sigma$ determines which automorphisms $\tau$ give a positive or a negative sign. This proves (1).

Finally assume $A=B=1$. By Lemma~\ref{lem:local},
\[
\nrs{\eta,\ell}{\pp}\equiv\eta^{(\ell-1)/2}=(\eta^2)^{(\ell-1)/4}=\prod_m\eps_m^{(\ell-1)/4}\pmod\pp .
\]
Since $\eps_2$, $\eps_p$ and $\eps_{2p}$ are squares modulo $\pp$ (their symbols $A$, $B$, $AB$ are $1$, cf. Lemma~\ref{lem:quadsymbA}), each $\eps_m^{(\ell-1)/4}$ squares to $1$ modulo $\pp$, hence is $\pm1$. These quartic symbols do not depend on $\pp$ since $\N(\eps_m)=-1$ for $m\in\{2,p,2p\}$.
\end{proof}

Now we are able to prove the theorem that describes the $2$-rank in this subcase.

\begin{theorem}\label{thm:A5}
Let $p\equiv5\pmod 8$ and $\ell\equiv1\pmod 8$ be primes with $\leg p\ell=1$, and $K=\QQ(i,\sq2,\sq p,\sq\ell)$. Then $\rk\Cl(K)\in\{5,6,7\}$. More precisely:
\begin{enumerate}
\item $\rk\Cl(K)=5$ if and only if $\legf2\ell\neq\legf\ell2$ or $\legf p\ell\neq\legf\ell p$.
\item $\rk\Cl(K)=6$ if and only if $\legf2\ell=\legf\ell2$, $\legf p\ell=\legf\ell p$ and ($\ell\equiv9\pmod{16}$ or $\sigma=-1$).
\item $\rk\Cl(K)=7$ if and only if $\legf2\ell=\legf\ell2$, $\legf p\ell=\legf\ell p$, $\ell\equiv1\pmod{16}$ and $\sigma=1$.
\end{enumerate}
\end{theorem}

\begin{proof}
Let $\pp_0$ be a prime ideal of $k$ above $\ell$ and $\sigma=\nrs{\eta,\ell}{\pp_0}$. Recall that $t_\ell=8$, so $\rk\Cl(K)=7-e_\ell$, and that $e_\ell=\dim_{\FF_2}\phi_\ell(E_k)$ (Remark~\ref{rem:units-norm}). By Lemma~\ref{lem:symbA5}, $\phi_\ell(E_k)$ is generated by
\[
\phi_\ell(\zeta_8)=C\,\mathbf 1,\qquad \phi_\ell(\eps_2)=A\,\mathbf 1,\qquad \phi_\ell(\eps_p)=B\,\mathbf 1,\qquad \phi_\ell(\eta)=\big(\sigma\chi(\tau)\big)_{\tau\in G}.
\]
\begin{itemize}
\item Assume $(A,B)\neq(1,1)$, i.e. $\legf2\ell\neq\legf\ell2$ or $\legf p\ell\neq\legf\ell p$. Then $-\mathbf 1\in\phi_\ell(E_k)$ (since $A=-1$ or $B=-1$), and $\phi_\ell(\eta)$ is not constant since $\chi$ is non-trivial. Hence $\phi_\ell(E_k)=\{\mathbf 1,-\mathbf 1,\phi_\ell(\eta),-\phi_\ell(\eta)\}$. For instance, if $A=1$, $B=-1$ and $\ell\equiv9\pmod{16}$, then $\zeta_8$, $\eps_p$ and $\eta$ are not norms and $E_k/(E_k\cap\N_{K/k}(K^\times))=\{\bar1,\bar\eta,\bar\eps_p,\bar\eta\bar\eps_p\}$ with $\bar\zeta_8=\bar\eps_p$. In all cases $e_\ell=2$ and $\rk\Cl(K)=5$.
\item Assume $A=B=1$. Then $\phi_\ell(\eta)=\sigma\mathbf 1$ and $\phi_\ell(E_k)=\langle C\mathbf 1,\sigma\mathbf 1\rangle$. This group is trivial if and only if $C=\sigma=1$, i.e. $\ell\equiv1\pmod{16}$ and $\sigma=1$; then $e_\ell=0$ and $\rk\Cl(K)=7$. Otherwise ($\ell\equiv9\pmod{16}$ or $\sigma=-1$) it equals $\{\mathbf 1,-\mathbf 1\}$, $e_\ell=1$ and $\rk\Cl(K)=6$.
\end{itemize}
This proves the three items.
\end{proof}

In Table~\ref{tab:A5} we give some numerical examples illustrating the above theorem.

\begin{table}[ht]
\centering
\small
\renewcommand{\arraystretch}{1.15}
\begin{tabular}{rrcrrrrcccc}
\toprule
$p$ & $\ell$ & $\ell\bmod16$ & $A$ & $B$ & $C$ & $\sigma$ & $e$ & $7-e$ & $\rk\Cl(K)$\\ \midrule
5 & 41 & 9 & $+1$ & $-1$ & $-1$ & -- & 2 & 5 & 5\\
5 & 89 & 9 & $-1$ & $+1$ & $-1$ & -- & 2 & 5 & 5\\
13 & 17 & 1 & $-1$ & $-1$ & $+1$ & -- & 2 & 5 & 5\\
13 & 113 & 1 & $+1$ & $-1$ & $+1$ & -- & 2 & 5 & 5\\
5 & 521 & 9 & $+1$ & $+1$ & $-1$ & $-1$ & 1 & 6 & 6\\
13 & 569 & 9 & $+1$ & $+1$ & $-1$ & $-1$ & 1 & 6 & 6\\
13 & 857 & 9 & $+1$ & $+1$ & $-1$ & $+1$ & 1 & 6 & 6\\
13 & 881 & 1 & $+1$ & $+1$ & $+1$ & $-1$ & 1 & 6 & 6\\
13 & 953 & 9 & $+1$ & $+1$ & $-1$ & $-1$ & 1 & 6 & 6\\
29 & 1153 & 1 & $+1$ & $+1$ & $+1$ & $-1$ & 1 & 6 & 6\\
13 & 1889 & 1 & $+1$ & $+1$ & $+1$ & $+1$ & 0 & 7 & 7\\
37 & 1217 & 1 & $+1$ & $+1$ & $+1$ & $+1$ & 0 & 7 & 7\\
61 & 113 & 1 & $+1$ & $+1$ & $+1$ & $+1$ & 0 & 7 & 7\\ \bottomrule
\end{tabular}
\caption{Predicted versus computed $2$-rank, $p\equiv5\pmod8$ and $\ell$ of type A ($\sigma$ is shown when $A=B=1$).}\label{tab:A5}
\end{table}

\subsection{The prime is of type A with $p\equiv3\pmod8$}
Let $p\equiv3\pmod8$ and $\ell\equiv1\pmod8$ be primes with $\leg p\ell=1$, $k=\QQ(i,\sq2,\sq p)$ and $K=k(\sq\ell)$. As in the previous subsection $\ell$ splits completely in $k$ into eight prime divisors. Moreover, according to Lemma~\ref{lem:units}, a FSU of $k$ is given by
\[
E_k=\langle\zeta_8\ (\text{or } \zeta_{24}),\ \sqrt{\eps_p},\ \sqrt{\eps_{2p}},\ \theta\rangle\qquad\text{with}\quad\theta^2=\zeta_8\eps_2\sqrt{\eps_p}\sqrt{\eps_{2p}}.
\]
In the following lemma we compute the symbols of these units.

\begin{lemma}\label{lem:symbA3}
Let $\pp_0$ be a prime ideal of $k$ above $\ell$ and $\pp=\tau\pp_0$ where $\tau=\tau_{(\alpha,\beta,\gamma)}\in G$. Then the symbols $\nrs{u,\ell}{\pp}$ of the elements of the fundamental system are:
\begin{center}
\renewcommand{\arraystretch}{1.4}
\begin{tabular}{c|cccc}
$u$ & $\zeta_8$ or $\zeta_{24}$ & $\sqrt{\eps_p}$ & $\sqrt{\eps_{2p}}$ & $\theta$\\ \hline
$\nrs{u,\ell}{\pp}$ & $C$ & $B$ & $D$ & $\sigma\cdot C^{\alpha+\beta}\cdot B^{\beta+\gamma}\cdot D^\gamma$
\end{tabular}
\end{center}
where
\[
\sigma=\nrs{\theta,\ell}{\pp_0}\in\{\pm1\},\quad C=\legf\ell2=(-1)^{\frac{\ell-1}8},\quad B=\legf{\eps_p}{\qq_p},\quad D=\legf{\eps_{2p}}{\qq_{2p}},
\]
and $\qq_m$ is a prime ideal of $\QQ(\sq m)$ above $\ell$ for $m\in\{p,2p\}$. Moreover:
\begin{enumerate}
\item $\nrs{\eps_2,\ell}{\pp}=\legf2\ell\legf\ell2=CBD$ and $\nrs{\eps_p,\ell}{\pp}=\nrs{\eps_{2p},\ell}{\pp}=1$; in particular $BD=\legf2\ell$. Also $B,D\in\{\pm1\}$ do not depend on the choice of $\qq_p$ and $\qq_{2p}$.
\item If $(C,B,D)\neq(1,1,1)$, then exactly four of the eight primes have $\nrs{\theta,\ell}{\pp}=-1$.
\item If $C=B=D=1$, then $\nrs{\theta,\ell}{\pp}=\sigma$ for all eight primes, and
\[
\sigma=\legf{\zeta_8}{\pp}\legf{\eps_2}{\pp}\legf{\sqrt{\eps_p}}{\pp}\legf{\sqrt{\eps_{2p}}}{\pp},\qquad\text{where}\quad\legf v\pp:=v^{(\ell-1)/4}\bmod\pp\in\{\pm1\},
\]
independent of $\pp$.
\end{enumerate}
\end{lemma}

\begin{proof}
We prove the lemma in a few steps.

\emph{Step 1.} As in Lemma~\ref{lem:symbA5}, $\nrs{\zeta_8,\ell}{\pp}=(-1)^{(\ell-1)/8}$ for every prime $\pp$ of $k$ above $\ell$. Moreover, for $p=3$, $\zeta_{24}^{11}=\zeta_8\zeta_3$ and $\zeta_3=(\zeta_3^2)^2$ is a square, so the symbol of $\zeta_{24}$ is $C$ too.

\emph{Step 2.} For $p\equiv3\pmod4$ the units $\eps_p$, $\eps_{2p}$ have norm $1$ and $2\eps_p=u^2$, $2\eps_{2p}=w^2$ with $u\in\QQ(\sq p)$, $w\in\QQ(\sq{2p})$ (cf. \cite[Lemma 6]{BS25}). Then using Lemma~\ref{lem:local} we get
\[
\nrs{\sqrt{\eps_p},\ell}{\pp_0}=\big(\sqrt{\eps_p}\bmod\pp_0\big)^{(\ell-1)/2}=\eps_p^{(\ell-1)/4}\bmod\qq_p=B=\pm1,
\]
because its square is $\nrs{\eps_p}{\qq_p}=\nrs{u^2/2}{\qq_p}=\leg2\ell=1$. The other prime of $\QQ(\sq p)$ above $\ell$ is the conjugate $\qq_p'$, so $\legf{\eps_p}{\qq_p'}=\legf{\eps_p^{-1}}{\qq_p}=\legf{\eps_p}{\qq_p}$. Hence the symbol of $\sqrt{\eps_p}$ is $B$ at every $\pp$. Likewise the symbol of $\sqrt{\eps_{2p}}$ is $D$.

\emph{Step 3.} $\eps_2$ lies in $\QQ(\sq2)$, in which $\ell$ splits, so $\nrs{\eps_2,\ell}{\pp}=\legf2\ell\legf\ell2=:A$ (cf. \cite[Remark 4.7]{ACZ21}). Taking symbols in $\theta^2=\zeta_8\eps_2\sqrt{\eps_p}\sqrt{\eps_{2p}}$, whose left-hand side has symbol $1$, gives $1=C\cdot A\cdot B\cdot D$, i.e. $A=CBD$. Since $A=\legf2\ell C$ we get $BD=\legf2\ell$. These three steps prove the first item.

\emph{Step 4.} Let $\tau=\tau_{(\alpha,\beta,\gamma)}\in G$, $\pp=\tau\pp_0$, and let $x,y,z,w$ be the classes in $E_k/E_k^2$ of $\zeta_8$, $\sqrt{\eps_p}$, $\sqrt{\eps_{2p}}$ and $\theta$ respectively. Then modulo $E_k^2$ we have $\eps_2=xyz$. Moreover $\tau\eps_2=\eps_2$ or $-\eps_2^{-1}$ according to whether $\beta=0$ or $1$; $\tau\zeta_8=\zeta_8^{s_\tau}$ with $s_\tau=1,3,5$ or $7$ according to whether $(\alpha,\beta)=(0,0),(1,1),(0,1)$ or $(1,0)$; $\tau\eps_p=\eps_p^{(-1)^\gamma}$ and $\tau\eps_{2p}=\eps_{2p}^{(-1)^{\beta+\gamma}}$. Therefore
\begin{align*}
(\tau\theta/\theta)^2&=\pm\zeta_8^{s_\tau-1}\cdot\eps_2^{(-1)^\beta-1}\cdot\sqrt{\eps_p}^{\,(-1)^\gamma-1}\cdot\sqrt{\eps_{2p}}^{\,(-1)^{\beta+\gamma}-1}\\
&=\pm\zeta_8^{s_\tau-1}\cdot\eps_2^{-2\beta}\cdot\sqrt{\eps_p}^{\,-2\gamma}\cdot\sqrt{\eps_{2p}}^{\,-2(\beta+\gamma)}\\
&=\Big(\rho\cdot\eps_2^{-\beta}\cdot\sqrt{\eps_p}^{\,-\gamma}\cdot\sqrt{\eps_{2p}}^{\,-(\beta+\gamma)}\Big)^2,\qquad\text{with}\quad\rho^2=\pm\zeta_8^{s_\tau-1},
\end{align*}
where the value of $\beta+\gamma$ in the exponent of $\sqrt{\eps_{2p}}$ is taken modulo $2$ (the signs coming from $\tau\sqrt{\eps_p}=\pm\sqrt{\eps_p}^{\,(-1)^\gamma}$ and $\tau\sqrt{\eps_{2p}}=\pm\sqrt{\eps_{2p}}^{\,(-1)^{\beta+\gamma}}$ are absorbed in $\pm$). Since $\pm1$ and $\pm\zeta_8^{4}$ are squares of powers of $\zeta_8$, one checks that, modulo $E_k^2$, $\rho\equiv1$ if $\alpha=0$ (i.e. $s_\tau\in\{1,5\}$) and $\rho\equiv x$ if $\alpha=1$ (i.e. $s_\tau\in\{3,7\}$). Hence
\[
\tau\theta\equiv w\cdot x^{\alpha}\cdot(xyz)^\beta\cdot y^\gamma\cdot z^{\beta+\gamma}\equiv w\cdot x^{\alpha+\beta}\cdot y^{\beta+\gamma}\cdot z^{\gamma}\pmod{E_k^2}.
\]
Now, by transitivity of the action of $G$ on the primes above $\ell$ (and $\tau^{-1}=\tau$),
\[
\nrs{\theta,\ell}{\tau\pp_0}=\nrs{\tau\theta,\ell}{\pp_0}=\sigma\, C^{\alpha+\beta}B^{\beta+\gamma}D^\gamma,\qquad\sigma=\nrs{\theta,\ell}{\pp_0}.
\]
This proves the last column of the table.

\emph{Step 5.} As in Lemma~\ref{lem:symbA5}, consider the character
\[
\chi:G\longrightarrow\{\pm1\},\qquad\tau\longmapsto C^{\alpha+\beta}B^{\beta+\gamma}D^\gamma=C^\alpha(CB)^\beta(BD)^\gamma,
\]
which is trivial if and only if $C=CB=BD=1$, i.e. if and only if $C=B=D=1$. So if $(C,B,D)\neq(1,1,1)$ the kernel of $\chi$ has order $4$ and exactly four primes have symbol $-1$. This proves the second item.

\emph{Step 6.} If $C=B=D=1$, the character $\chi$ is trivial, so $\nrs{\theta,\ell}{\pp}=\sigma$ for all $\pp$. Moreover
\[
\nrs{\theta,\ell}{\pp}\equiv\theta^{(\ell-1)/2}=(\theta^2)^{(\ell-1)/4}=(\zeta_8\eps_2\sqrt{\eps_p}\sqrt{\eps_{2p}})^{(\ell-1)/4}\pmod\pp,
\]
and each of $\zeta_8,\eps_2,\sqrt{\eps_p},\sqrt{\eps_{2p}}$ is a square modulo $\pp$ (their symbols $C$, $A=CBD$, $B$, $D$ are all equal to $1$), so each power $v^{(\ell-1)/4}$ is $\pm1$. This gives the formula for $\sigma$ in the third item and completes the proof.
\end{proof}

Using Lemma~\ref{lem:symbA3} we can prove the following theorem, which gives the exact value of the $2$-rank of the $2$-class group in this subcase.

\begin{theorem}\label{thm:A3}
Let $p\equiv3\pmod 8$ and $\ell\equiv1\pmod 8$ be primes with $\leg p\ell=1$, and $K=\QQ(i,\sq2,\sq p,\sq\ell)$. Then $\rk\Cl(K)\in\{5,6,7\}$. More precisely:
\begin{enumerate}
\item $\rk\Cl(K)=5$ if and only if $\ell\equiv9\pmod{16}$, or $\legf2\ell=-1$, or $\legf{\eps_p}{\qq_p}=-1$.
\item $\rk\Cl(K)=7$ if and only if $\ell\equiv1\pmod{16}$, $\legf2\ell=1$, $\legf{\eps_p}{\qq_p}=1$ and $\sigma=1$.
\item $\rk\Cl(K)=6$ if and only if $\ell\equiv1\pmod{16}$, $\legf2\ell=1$, $\legf{\eps_p}{\qq_p}=1$ and $\sigma=-1$.
\end{enumerate}
\end{theorem}

\begin{proof}
Let $\pp_0$ be a prime of $k$ above $\ell$ and $\sigma=\nrs{\theta,\ell}{\pp_0}$. Recall that $t_\ell=8$ and $\rk\Cl(K)=7-e_\ell$. Note that, since $BD=\legf2\ell$, the condition $(C,B,D)=(1,1,1)$ is equivalent to ``$\ell\equiv1\pmod{16}$, $\legf2\ell=1$ and $\legf{\eps_p}{\qq_p}=1$''.
\begin{itemize}
\item Assume $(C,B,D)\neq(1,1,1)$. Then one of the constant vectors $\phi_\ell(\zeta_8)=C\mathbf 1$, $\phi_\ell(\sqrt{\eps_p})=B\mathbf 1$, $\phi_\ell(\sqrt{\eps_{2p}})=D\mathbf 1$ equals $-\mathbf 1$, while by Lemma~\ref{lem:symbA3} the symbol of $\theta$ takes both values. More precisely:
\begin{enumerate}
\item[a)] If $\ell\equiv9\pmod{16}$ ($C=-1$), then $\zeta_8\notin\N_{K/k}(K^\times)$ (symbol $-1$ at all eight primes), $\theta\notin\N_{K/k}(K^\times)$ and $\bar\theta\neq\bar\zeta_8$. Hence $E_k/(E_k\cap\N_{K/k}(K^\times))=\{\bar1,\bar\zeta_8,\bar\theta,\bar\zeta_8\bar\theta\}$.
\item[b)] If $C=1$ and $B=-1$, then $\sqrt{\eps_p}$ has symbol $-1$ at all eight primes, and as above $E_k/(E_k\cap\N_{K/k}(K^\times))=\{\bar1,\overline{\sqrt{\eps_p}},\bar\theta,\overline{\sqrt{\eps_p}}\bar\theta\}$.
\item[c)] If $C=B=1$ and $D=-1$ (i.e. $\legf2\ell=-1$), then $\sqrt{\eps_{2p}}\notin\N_{K/k}(K^\times)$ and $E_k/(E_k\cap\N_{K/k}(K^\times))=\{\bar1,\overline{\sqrt{\eps_{2p}}},\bar\theta,\overline{\sqrt{\eps_{2p}}}\bar\theta\}$.
\end{enumerate}
In the three cases $e_\ell=2$, therefore $\rk\Cl(K)=5$.
\item Assume $C=B=D=1$. By Lemma~\ref{lem:symbA3}, $\zeta_8$, $\sqrt{\eps_p}$, $\sqrt{\eps_{2p}}$ (hence $\eps_p$, $\eps_{2p}$) and $\eps_2$ (symbol $A=CBD=1$) are norms, so $E_k/(E_k\cap\N_{K/k}(K^\times))\subseteq\{\bar1,\bar\theta\}$ and $e_\ell\leq1$. Moreover $e_\ell=0$ if and only if $\theta$ is a norm, i.e. (Lemma~\ref{lem:symbA3}) if and only if $\sigma=1$. Hence $\rk\Cl(K)=7$ if $\sigma=1$, and $6$ if $\sigma=-1$.
\end{itemize}
Together these cases give 1), 2), 3).
\end{proof}

In Table~\ref{tab:A3} we give some numerical examples illustrating Theorem~\ref{thm:A3}.

\begin{table}[ht]
\centering
\small
\renewcommand{\arraystretch}{1.15}
\begin{tabular}{rrcrrrrcccc}
\toprule
$p$ & $\ell$ & $\ell\bmod16$ & $\legf2\ell$ & $B$ & $C$ & $\sigma$ & $e$ & $7-e$ & $\rk\Cl(K)$\\ \midrule
3 & 73 & 9 & $+1$ & $-1$ & $-1$ & -- & 2 & 5 & 5\\
3 & 97 & 1 & $-1$ & $-1$ & $+1$ & -- & 2 & 5 & 5\\
3 & 193 & 1 & $-1$ & $+1$ & $+1$ & -- & 2 & 5 & 5\\
11 & 89 & 9 & $+1$ & $-1$ & $-1$ & -- & 2 & 5 & 5\\
11 & 97 & 1 & $-1$ & $+1$ & $+1$ & -- & 2 & 5 & 5\\
19 & 17 & 1 & $-1$ & $+1$ & $+1$ & -- & 2 & 5 & 5\\
19 & 73 & 9 & $+1$ & $+1$ & $-1$ & -- & 2 & 5 & 5\\
59 & 17 & 1 & $-1$ & $-1$ & $+1$ & -- & 2 & 5 & 5\\
67 & 17 & 1 & $-1$ & $+1$ & $+1$ & -- & 2 & 5 & 5\\
83 & 17 & 1 & $-1$ & $-1$ & $+1$ & -- & 2 & 5 & 5\\
67 & 1777 & 1 & $+1$ & $+1$ & $+1$ & $-1$ & 1 & 6 & 6\\
11 & 881 & 1 & $+1$ & $+1$ & $+1$ & $-1$ & 1 & 6 & 6\\
19 & 1201 & 1 & $+1$ & $+1$ & $+1$ & $-1$ & 1 & 6 & 6\\
3 & 1153 & 1 & $+1$ & $+1$ & $+1$ & $+1$ & 0 & 7 & 7\\
11 & 353 & 1 & $+1$ & $+1$ & $+1$ & $+1$ & 0 & 7 & 7\\
11 & 577 & 1 & $+1$ & $+1$ & $+1$ & $+1$ & 0 & 7 & 7\\
19 & 1217 & 1 & $+1$ & $+1$ & $+1$ & $+1$ & 0 & 7 & 7\\
43 & 337 & 1 & $+1$ & $+1$ & $+1$ & $+1$ & 0 & 7 & 7\\
43 & 1153 & 1 & $+1$ & $+1$ & $+1$ & $+1$ & 0 & 7 & 7\\ \bottomrule
\end{tabular}
\caption{Predicted versus computed $2$-rank for $p\equiv3\pmod 8$ and $\ell$ of type A ($\sigma$ is shown when $B=C=D=1$).}\label{tab:A3}
\end{table}

\subsection{The prime is of type B}
Let $\ell$ be a prime of type B, $\pp_0$ a prime ideal of $k$ above $\ell$ and $\pp=\tau\pp_0$ where $\tau=\tau_{(\alpha,\beta,\gamma)}\in G$. We denote by $\Frob:=\tau_{(\alpha_g,\beta_g,\gamma_g)}\in G$ the Frobenius automorphism of $\ell$ (which is not trivial in this subcase), and $g=\Frob$. Table~\ref{tab:frob} describes the Frobenius and its fixed field according to $\ell\bmod8$ and $\leg p\ell$.

\begin{table}[ht]
\centering
\renewcommand{\arraystretch}{1.25}
\begin{tabular}{cccccc}
\toprule
row & $\ell\bmod8$ & $\leg p\ell$ & $\Frob$ & decomposition field $E$\\ \midrule
R1 & 1 & $-1$ & $(0,0,1)$ & $\QQ(i,\sq2)$\\
R2 & 3 & $+1$ & $(1,1,0)$ & $\QQ(\sq{-2},\sq p)$\\
R3 & 3 & $-1$ & $(1,1,1)$ & $\QQ(\sq{-2},\sq{-p})$\\
R4 & 5 & $+1$ & $(0,1,0)$ & $\QQ(i,\sq p)$\\
R5 & 5 & $-1$ & $(0,1,1)$ & $\QQ(i,\sq{2p})$\\
R6 & 7 & $+1$ & $(1,0,0)$ & $\QQ(\sq2,\sq p)=k^+$\\
R7 & 7 & $-1$ & $(1,0,1)$ & $\QQ(\sq2,\sq{-p})$\\ \bottomrule
\end{tabular}
\caption{$\Frob$ and its fixed field.}\label{tab:frob}
\end{table}

\subsubsection{The case $p\equiv5\pmod8$}
According to Lemma~\ref{lem:units}, a fundamental system of units of $k$ is $E_k=\langle\zeta_8,\eps_2,\eps_p,\eta\rangle$ with $\eta=\sqrt{\eps_2\eps_p\eps_{2p}}$.

\begin{lemma}\label{lem:symbB5}
Under the above assumptions the symbols $\nrs{u,\ell}{\pp}$ of the elements of the fundamental system are:
\begin{center}
\renewcommand{\arraystretch}{1.4}
\begin{tabular}{c|cccc}
$u$ & $\zeta_8$ & $\eps_2$ & $\eps_p$ & $\eta$\\ \hline
$\nrs{u,\ell}{\pp}$ & $C'$ & $A'$ & $B'$ & $\sigma\cdot A'^{\gamma}\cdot B'^{\beta}$
\end{tabular}
\end{center}
where $\sigma=\nrs{\eta,\ell}{\pp_0}\in\{\pm1\}$, $C'=\leg2\ell$,
\[
A'=\begin{cases}\leg{-1}\ell & \text{if }\leg2\ell=-1,\\ 1 & \text{if }\leg2\ell=1,\end{cases}
\qquad\text{and}\qquad
B'=\begin{cases}\leg{-1}\ell & \text{if }\leg p\ell=-1,\\ 1 & \text{if }\leg p\ell=1.\end{cases}
\]
Moreover:
\begin{enumerate}
\item $\nrs{\eps_{2p},\ell}{\pp}=A'B'$ for every $\pp\mid\ell$, and $A'^{\gamma_g}B'^{\beta_g}=1$, so that the formula for $\eta$ is well defined on $G/\langle g\rangle$.
\item If $(A',B')\neq(1,1)$ (i.e. rows R2, R3, R7), exactly two of the four primes have $\nrs{\eta,\ell}{\pp}=-1$.
\item If $A'=B'=1$ (rows R1, R4, R5, R6), then $\nrs{\eta,\ell}{\pp}=\sigma$ for all four primes, and
\begin{center}
\renewcommand{\arraystretch}{1.4}
\begin{tabular}{ccc}
\toprule
row & $\ell\bmod8$, $\leg p\ell$ & $\sigma$\\ \midrule
R1 & $1$, $-1$ & $\legf2\ell\legf\ell2$\\
R4 & $5$, $+1$ & $\legf p\ell\legf\ell p$\\
R5 & $5$, $-1$ & $-\legf{2p}\ell\legf{2\ell}p\legf{p\ell}2$\\
R6 & $7$, $+1$ & $+1$\\ \bottomrule
\end{tabular}
\end{center}
\end{enumerate}
\end{lemma}

\begin{proof}
Notice that every prime ideal $\pp$ of $k$ above $\ell$ has residue degree $2$, so its residue field is $\FF_{\ell^2}$, and according to \cite[p.~336]{Ne99}, for all $u\in E_k$,
\[
\nrs{u,\ell}{\pp}=u^{(\ell^2-1)/2}\bmod\pp.
\]
As in Lemma~\ref{lem:symbA3} we divide the proof into the following steps.

\emph{Step 1: Reduction to $E=k^{\langle\Frob\rangle}$.} Since $\pp$ is inert over $\qq=\pp\cap E$ with Frobenius $\Frob$, for all $u\in\mathcal O_k$ we have $u^\ell\equiv\Frob(u)\pmod\pp$, so
\[
u^{(\ell^2-1)/2}=(u^{\ell+1})^{(\ell-1)/2}\equiv\big(u\,\Frob(u)\big)^{(\ell-1)/2}\pmod\pp .
\]
Therefore
\[
\nrs{u,\ell}{\pp}=\leg{\N_{k/E}(u)}{\qq}_\ell
\]
is the Legendre symbol at the prime $\qq$ (which has residue field $\FF_\ell$).

\emph{Step 2: Symbols of $\zeta_8$, $\eps_2$ and $\eps_p$.}
\begin{itemize}
\item $\zeta_8$ has order $8$ in $\FF_{\ell^2}^\times$ and $\zeta_8^{(\ell^2-1)/2}=1$ iff $16\mid\ell^2-1$ iff $\ell\equiv\pm1\pmod 8$. Hence $\nrs{\zeta_8,\ell}{\pp}=\leg2\ell=:C'$.
\item We discuss the different values of $\ell$ as listed in Table~\ref{tab:frob}, each time using Step 1. For R1 we have
\[
\nrs{\eps_2,\ell}{\pp}=\leg{\N_{k/\QQ(i,\sq2)}(\eps_2)}{\qq}_\ell=\leg{\eps_2^2}{\qq}_\ell=1,\quad
\nrs{\eps_p,\ell}{\pp}=\leg{-1}\ell=1,\quad
\nrs{\eps_{2p},\ell}{\pp}=\leg{-1}\ell=1.
\]
For R2 we have
\begin{gather*}
\nrs{\eps_2,\ell}{\pp}=\leg{\N_{k/\QQ(\sq p,\sq{-2})}(\eps_2)}{\qq}_\ell=\leg{-1}\ell=-1,\\
\nrs{\eps_p,\ell}{\pp}=\leg{\eps_p^2}{\qq}_\ell=1,\qquad
\nrs{\eps_{2p},\ell}{\pp}=\leg{-1}\ell=-1.
\end{gather*}
Similarly we treat all the rows of Table~\ref{tab:frob} and we get the values of $A':=\nrs{\eps_2,\ell}{\pp}$ and $B':=\nrs{\eps_p,\ell}{\pp}$ stated above.
\end{itemize}

\emph{Step 3: Symbol of $\eta$.} Let $\tau=\tau_{(\alpha,\beta,\gamma)}\in G$. According to Lemma~\ref{lem:normeta},
\[
(\tau\eta/\eta)^2=\pm\eps_2^{-2\beta}\eps_p^{-2\gamma}\eps_{2p}^{-2(\beta+\gamma\bmod 2)};
\]
hence, since $\eps_{2p}\equiv\eps_2\eps_p\pmod{E_k^2}$, modulo $E_k^2$ it follows that $\tau\eta\equiv\eta\,\eps_2^\gamma\eps_p^\beta$. By transitivity of the action of $G$ on the prime ideals of $k$ above $\ell$, for $\pp=\tau\pp_0$ we have $\nrs{\eta,\ell}{\tau\pp_0}=\nrs{\tau^{-1}\eta,\ell}{\pp_0}=\sigma A'^\gamma B'^\beta$, where $\sigma=\nrs{\eta,\ell}{\pp_0}$. As $\Frob$ fixes $\pp_0$, applying this to $\tau=\Frob$ gives $A'^{\gamma_g}B'^{\beta_g}=1$. This proves the first table of the lemma and the first item.

\emph{Step 4: Precise signs.} We use the same argument as before. The map $\tau\mapsto A'^\gamma B'^\beta$ is a character of $G/\langle g\rangle\simeq(\ZZ/2\ZZ)^2$. It is non-trivial iff $(A',B')\neq(1,1)$, and then it takes the value $-1$ on exactly $2$ of the $4$ classes. The rows with $(A',B')\neq(1,1)$ are R2 ($A'=-1$), R3 ($A'=B'=-1$) and R7 ($B'=-1$). This proves the second item.

Finally, if $A'=B'=1$ the symbol of $\eta$ is the constant $\sigma$. By Step 1, $\sigma=\leg{\eta\,\Frob(\eta)}{\qq}_\ell$ and, as in the proof of Lemma~\ref{lem:normeta}, $(\eta\,\Frob\eta)^2=\prod_m\eps_m\Frob(\eps_m)$, where each factor is $-1$ if $\Frob$ moves $\sq m$ and $\eps_m^2$ otherwise. Hence $\eta\,\Frob(\eta)=\pm\eps_2$ in R1 ($\Frob=\tau_{(0,0,1)}$), $\pm\eps_p$ in R4 ($\Frob=\tau_{(0,1,0)}$), $\pm\eps_{2p}$ in R5 ($\Frob=\tau_{(0,1,1)}$), and $=\eta^2$ in R6 ($\Frob$ is the complex conjugation and $\eta$ is real). In R1, R4, R5 we have $\ell\equiv1\pmod4$, so the sign is a square and $\sigma=\leg{\eps_m}{\qq}_\ell$ with $\ell$ split in $\QQ(\sq m)$:
\begin{itemize}
\item R1, $m=2$ ($\ell\equiv1\pmod 8$): $\sigma=\legf2\ell\legf\ell2$ (cf. \cite[Remark 4.7]{ACZ21}).
\item R4, $m=p$ ($\leg p\ell=1$, $\ell\equiv1\pmod 4$, $p\equiv1\pmod4$): $\sigma=\legf p\ell\legf\ell p$ (cf. \cite[Lemme 4.2]{MoMo05}).
\item R5, $m=2p$: here $\leg2\ell=\leg p\ell=-1$ and $\N(\eps_{2p})=-1$, so by \cite[Lemme 4.2]{MoMo05} the unit $\eps_{2p}$ is a norm in $F(\sq\ell)/F$ (with $F=\QQ(\sq{2p})$) iff $q(F(\sq\ell))=2$, i.e. $\leg{\eps_{2p},\ell}{\qq}_\ell=(-1)^{q(F(\sq\ell))}$; and since $\leg2p=-1$, the remark following \cite[Lemme 4.2]{MoMo05} gives $q(F(\sq\ell))=2$ iff $\legf{2p}\ell\legf{2\ell}p\legf{p\ell}2=-1$. Hence $\sigma=-\legf{2p}\ell\legf{2\ell}p\legf{p\ell}2$.
\item R6 ($\Frob$ is the complex conjugation): $\eta$ real gives $\Frob(\eta)=\eta$, so the residue of $\eta$ at $\pp$ is fixed by the Frobenius, hence lies in $\FF_\ell$, and $\sigma=+1$.
\end{itemize}
This proves the last item.
\end{proof}

\begin{theorem}\label{thm:B5}
Let $p\equiv5\pmod 8$ be a prime, $\ell$ an odd prime of type B, and $K=\QQ(i,\sq2,\sq p,\sq\ell)$. Then $\rk\Cl(K)\in\{1,2,3\}$. More precisely:
\begin{enumerate}
\item $\rk\Cl(K)=1$ if and only if $\ell\equiv3\pmod8$, or $\ell\equiv7\pmod 8$ and $\leg p\ell=-1$ (i.e. $(A',B')\neq(1,1)$).
\item $\rk\Cl(K)=2$ if and only if $\ell\equiv5\pmod 8$, or ($\ell\equiv1\pmod8$, $\leg p\ell=-1$ and $\legf2\ell\neq\legf\ell2$).
\item $\rk\Cl(K)=3$ if and only if $\ell\equiv7\pmod 8$ and $\leg p\ell=1$, or ($\ell\equiv1\pmod 8$, $\leg p\ell=-1$ and $\legf2\ell=\legf\ell2$).
\end{enumerate}
In particular $\Cl_2(K)$ is never trivial, and it is cyclic if and only if we are in case 1).
\end{theorem}

\begin{proof}
Let $\pp_0$ be a prime of $k$ above $\ell$ and $\sigma=\nrs{\eta,\ell}{\pp_0}$. Here $t_\ell=4$, so $\rk\Cl(K)=t_\ell-1-e_\ell=3-e_\ell$.
\begin{itemize}
\item Assume $(A',B')\neq(1,1)$ (rows R2, R3, R7). By Lemma~\ref{lem:symbB5} the symbol of $\eta$ takes both values, so $\eta\notin\N_{K/k}(K^\times)$, whereas $\zeta_8,\eps_2,\eps_p$ have constant symbols. A unit among them is not a norm: $\eps_2$ in R2 ($A'=-1$, $\bar\zeta_8=\bar\eps_2$), $\eps_2$ in R3 ($A'=B'=C'=-1$, so $\bar\zeta_8=\bar\eps_2=\bar\eps_p$), $\eps_p$ in R7 ($B'=-1$). Hence $E_k/(E_k\cap\N_{K/k}(K^\times))=\{\bar1,\bar u,\bar\eta,\bar u\bar\eta\}$ with $u=\eps_2,\eps_2,\eps_p$ respectively, so $e_\ell=2$ and $\rk\Cl(K)=3-2=1$.
\item Assume $\ell\equiv5\pmod 8$ (rows R4, R5). Then $A'=B'=1$ and $C'=\leg2\ell=-1$, so $\zeta_8\notin\N_{K/k}(K^\times)$ while $\eps_2,\eps_p,\eps_{2p}$ are norms, and by Lemma~\ref{lem:symbB5} $\eta$ has the constant symbol $\sigma$, hence $\bar\eta\in\{\bar1,\bar\zeta_8\}$. So $E_k/(E_k\cap\N_{K/k}(K^\times))=\{\bar1,\bar\zeta_8\}$, $e_\ell=1$ and $\rk\Cl(K)=2$.
\item Assume $\ell\equiv1\pmod 8$ and $\leg p\ell=-1$ (row R1), or $\ell\equiv7\pmod 8$ and $\leg p\ell=1$ (row R6). Then $C'=A'=B'=1$: $\zeta_8,\eps_2,\eps_p,\eps_{2p}$ are norms and $E_k/(E_k\cap\N_{K/k}(K^\times))\subseteq\{\bar1,\bar\eta\}$, with $\bar\eta=\bar1$ iff $\sigma=1$. In R6, $\sigma=1$, so $e_\ell=0$ and $\rk\Cl(K)=3$. In R1, $\sigma=\legf2\ell\legf\ell2$ (cf. Lemma~\ref{lem:symbB5}): $e_\ell=0$ and the rank is $3$ if $\legf2\ell=\legf\ell2$, while $e_\ell=1$ and the rank is $2$ otherwise.
\end{itemize}
The three cases cover all the type B rows R1--R7 and give 1), 2), 3).
\end{proof}

We illustrate Theorem~\ref{thm:B5} with the numerical examples of Table~\ref{tab:B5}.

\begin{table}[ht]
\centering
\small
\renewcommand{\arraystretch}{1.12}
\begin{tabular}{rrcrcrrrccc}
\toprule
$p$ & $\ell$ & $\ell\bmod8$ & $\leg p\ell$ & row & $A'$ & $B'$ & $\sigma$ & $e$ & $3-e$ & $\rk\Cl(K)$\\ \midrule
13 & 41 & 1 & $-1$ & R1 & $+1$ & $+1$ & $+1$ & 0 & 3 & 3\\
101 & 41 & 1 & $-1$ & R1 & $+1$ & $+1$ & $+1$ & 0 & 3 & 3\\
29 & 17 & 1 & $-1$ & R1 & $+1$ & $+1$ & $-1$ & 1 & 2 & 2\\
37 & 17 & 1 & $-1$ & R1 & $+1$ & $+1$ & $-1$ & 1 & 2 & 2\\
13 & 3 & 3 & $+1$ & R2 & $-1$ & $+1$ & -- & 2 & 1 & 1\\
37 & 3 & 3 & $+1$ & R2 & $-1$ & $+1$ & -- & 2 & 1 & 1\\
61 & 3 & 3 & $+1$ & R2 & $-1$ & $+1$ & -- & 2 & 1 & 1\\
29 & 3 & 3 & $-1$ & R3 & $-1$ & $-1$ & -- & 2 & 1 & 1\\
101 & 3 & 3 & $-1$ & R3 & $-1$ & $-1$ & -- & 2 & 1 & 1\\
29 & 5 & 5 & $+1$ & R4 & $+1$ & $+1$ & $+1$ & 1 & 2 & 2\\
101 & 5 & 5 & $+1$ & R4 & $+1$ & $+1$ & $+1$ & 1 & 2 & 2\\
13 & 5 & 5 & $-1$ & R5 & $+1$ & $+1$ & $+1$ & 1 & 2 & 2\\
37 & 5 & 5 & $-1$ & R5 & $+1$ & $+1$ & $-1$ & 1 & 2 & 2\\
53 & 5 & 5 & $-1$ & R5 & $+1$ & $+1$ & $+1$ & 1 & 2 & 2\\
29 & 7 & 7 & $+1$ & R6 & $+1$ & $+1$ & $+1$ & 0 & 3 & 3\\
37 & 7 & 7 & $+1$ & R6 & $+1$ & $+1$ & $+1$ & 0 & 3 & 3\\
53 & 7 & 7 & $+1$ & R6 & $+1$ & $+1$ & $+1$ & 0 & 3 & 3\\
5 & 7 & 7 & $-1$ & R7 & $+1$ & $-1$ & -- & 2 & 1 & 1\\
13 & 7 & 7 & $-1$ & R7 & $+1$ & $-1$ & -- & 2 & 1 & 1\\
101 & 7 & 7 & $-1$ & R7 & $+1$ & $-1$ & -- & 2 & 1 & 1\\ \bottomrule
\end{tabular}
\caption{Predicted versus computed $2$-rank for $p\equiv5\pmod 8$ and $\ell$ of type B ($\sigma$ is shown when $A'=B'=1$).}\label{tab:B5}
\end{table}

\subsubsection{The case $p\equiv3\pmod8$}
According to Lemma~\ref{lem:units}, a fundamental system of units of $k$ is $E_k=\langle\zeta,\sqrt{\eps_p},\sqrt{\eps_{2p}},\theta\rangle$ with $\zeta=\zeta_{24}$ or $\zeta_8$ and $\theta^2=\zeta_8\eps_2\sqrt{\eps_p}\sqrt{\eps_{2p}}$. The following lemma gives the values of the symbols of these units.

\begin{lemma}\label{lem:symbB3}
Under the above assumptions the symbols $\nrs{u,\ell}{\pp}$ of the elements of the fundamental system are:
\begin{center}
\renewcommand{\arraystretch}{1.4}
\begin{tabular}{c|cccc}
$u$ & $\zeta_8$ & $\sqrt{\eps_p}$ & $\sqrt{\eps_{2p}}$ & $\theta$\\ \hline
$\nrs{u,\ell}{\pp}$ & $C'$ & $B'$ & $D'$ & $\sigma\cdot C'^{\alpha+\beta}\cdot B'^{\beta+\gamma}\cdot D'^{\gamma}$
\end{tabular}
\end{center}
where $\sigma=\nrs{\theta,\ell}{\pp_0}\in\{\pm1\}$, $C'=\leg2\ell$ and, with $t=\leg2\ell$, $m=\leg{-1}\ell$,
\[
B'=\begin{cases}m^{\beta_g}t & \gamma_g=0,\\ m^{\beta_g+1} & \gamma_g=1,\end{cases}
\qquad
D'=\begin{cases}m^{\beta_g}t & \beta_g=\gamma_g,\\ m^{\beta_g+1} & \beta_g\neq\gamma_g.\end{cases}
\]
Equivalently: $C'=-1\iff\ell\equiv\pm3\pmod8$; $B'=-1\iff(\ell\equiv5\pmod8,\ \leg p\ell=1)$ or $(\ell\equiv7\pmod8,\ \leg p\ell=-1)$; $D'=-1\iff(\ell\equiv5\pmod 8,\ \leg p\ell=-1)$ or $(\ell\equiv7\pmod8,\ \leg p\ell=-1)$. Moreover:
\begin{enumerate}
\item $\nrs{\eps_2,\ell}{\pp}=A':=C'B'D'$ ($A'=-1\iff\ell\equiv3\pmod 8$), $\nrs{\eps_p,\ell}{\pp}=\nrs{\eps_{2p},\ell}{\pp}=1$, and $C'^{\alpha_g+\beta_g}B'^{\beta_g+\gamma_g}D'^{\gamma_g}=1$, so that the formula for $\theta$ is well defined on $G/\langle g\rangle$.
\item If $(C',B',D')\neq(1,1,1)$ (rows R2, R3, R4, R5, R7), exactly two of the four primes have $\nrs{\theta,\ell}{\pp}=-1$.
\item If $C'=B'=D'=1$ (rows R1, R6), then $\nrs{\theta,\ell}{\pp}=\sigma$ for all four primes, and
\begin{center}
\renewcommand{\arraystretch}{1.4}
\begin{tabular}{ccc}
\toprule
row & $\ell\bmod8$, $\leg p\ell$ & $\sigma$\\ \midrule
R1 & $1$, $-1$ & $\legf2\ell$\\
R6 & $7$, $+1$ & $(-1)^{(\ell+1)/8}$ \ (i.e. $-1$ iff $\ell\equiv7\pmod{16}$)\\ \bottomrule
\end{tabular}
\end{center}
\end{enumerate}
\end{lemma}

\begin{proof}
As in the proofs of Lemmas~\ref{lem:symbA3} and \ref{lem:symbB5}.
\end{proof}

Now we give the last theorem of this subsection, which gives the $2$-rank of the $2$-class group of $K$.

\begin{theorem}\label{thm:B3}
Let $p\equiv3\pmod 8$ be a prime, $\ell$ an odd prime of type B, and $K=\QQ(i,\sq2,\sq p,\sq\ell)$. Then $\rk\Cl(K)\in\{1,2,3\}$. More precisely:
\begin{enumerate}
\item $\rk\Cl(K)=1$ if and only if $\ell\equiv3\pmod 8$, or $\ell\equiv5\pmod8$, or ($\ell\equiv7\pmod 8$ and $\leg p\ell=-1$).
\item $\rk\Cl(K)=2$ if and only if ($\ell\equiv1\pmod 8$, $\leg p\ell=-1$ and $\legf2\ell=-1$), or ($\ell\equiv7\pmod{16}$ and $\leg p\ell=1$).
\item $\rk\Cl(K)=3$ if and only if ($\ell\equiv1\pmod 8$, $\leg p\ell=-1$ and $\legf2\ell=1$), or ($\ell\equiv15\pmod{16}$ and $\leg p\ell=1$).
\end{enumerate}
In particular $\Cl_2(K)$ is never trivial, and it is cyclic if and only if we are in case 1).
\end{theorem}

\begin{proof}
Let $\pp_0$ be a prime of $k$ above $\ell$ and $\sigma=\nrs{\theta,\ell}{\pp_0}$. By the ambiguous class number formula, $\rk\Cl(K)=t_\ell-1-e_\ell=3-e_\ell$.
\begin{itemize}
\item Assume $(C',B',D')\neq(1,1,1)$ (rows R2, R3, R4, R5, R7), i.e. $\ell\equiv3,5\pmod8$, or $\ell\equiv7\pmod 8$ and $\leg p\ell=-1$. At least one of $\zeta_8,\sqrt{\eps_p},\sqrt{\eps_{2p}}$ has symbol $-1$ at all four primes, hence is not a norm: $\zeta_8$ in R2, R3 ($C'=-1$, $B'=D'=1$); $\zeta_8$ and $\sqrt{\eps_p}$ in R4 ($C'=B'=-1$, $D'=1$, with $\bar\zeta_8=\overline{\sqrt{\eps_p}}$); $\zeta_8$ and $\sqrt{\eps_{2p}}$ in R5 ($C'=D'=-1$, $B'=1$); $\sqrt{\eps_p}$ and $\sqrt{\eps_{2p}}$ in R7 ($C'=1$, $B'=D'=-1$). By Lemma~\ref{lem:symbB3} the symbol of $\theta$ takes both values, so $\theta\notin\N_{K/k}(K^\times)$ and $\bar\theta$ is not one of the classes of the constant units. Hence $E_k/(E_k\cap\N_{K/k}(K^\times))=\{\bar1,\bar u,\bar\theta,\bar u\bar\theta\}$ with $u$ a non-norm among the three constant generators, so $e_\ell=2$ and $\rk\Cl(K)=3-2=1$.
\item Assume $(C',B',D')=(1,1,1)$: $\ell\equiv1\pmod 8$ and $\leg p\ell=-1$ (R1), or $\ell\equiv7\pmod 8$ and $\leg p\ell=1$ (R6). Then $\zeta_8,\sqrt{\eps_p},\sqrt{\eps_{2p}}$ and $\eps_2$ ($A'=C'B'D'=1$) are norms, so $E_k/(E_k\cap\N_{K/k}(K^\times))\subseteq\{\bar1,\bar\theta\}$ with $\bar\theta=\bar1$ iff $\sigma=1$ (cf. Lemma~\ref{lem:symbB3}). In R1, $\sigma=\legf2\ell$: $e_\ell=0$ and the rank is $3$ if $\legf2\ell=1$; $e_\ell=1$ and the rank is $2$ if $\legf2\ell=-1$. In R6, $\sigma=(-1)^{(\ell+1)/8}$: $e_\ell=0$ and the rank is $3$ if $\ell\equiv15\pmod{16}$; $e_\ell=1$ and the rank is $2$ if $\ell\equiv7\pmod{16}$.
\end{itemize}
This covers the rows R1--R7 and gives 1), 2), 3).
\end{proof}

The following table gives some numerical examples illustrating the above theorem.

\begin{table}[ht]
\centering
\small
\renewcommand{\arraystretch}{1.12}
\begin{tabular}{rrcrcrrrrccc}
\toprule
$p$ & $\ell$ & $\ell\bmod16$ & $\leg p\ell$ & row & $C'$ & $B'$ & $D'$ & $\sigma$ & $e$ & $3-e$ & $\rk\Cl(K)$\\ \midrule
11 & 73 & 9 & $-1$ & R1 & $+1$ & $+1$ & $+1$ & $+1$ & 0 & 3 & 3\\
43 & 73 & 9 & $-1$ & R1 & $+1$ & $+1$ & $+1$ & $+1$ & 0 & 3 & 3\\
3 & 17 & 1 & $-1$ & R1 & $+1$ & $+1$ & $+1$ & $-1$ & 1 & 2 & 2\\
11 & 17 & 1 & $-1$ & R1 & $+1$ & $+1$ & $+1$ & $-1$ & 1 & 2 & 2\\
19 & 3 & 3 & $+1$ & R2 & $-1$ & $+1$ & $+1$ & -- & 2 & 1 & 1\\
43 & 3 & 3 & $+1$ & R2 & $-1$ & $+1$ & $+1$ & -- & 2 & 1 & 1\\
67 & 3 & 3 & $+1$ & R2 & $-1$ & $+1$ & $+1$ & -- & 2 & 1 & 1\\
11 & 3 & 3 & $-1$ & R3 & $-1$ & $+1$ & $+1$ & -- & 2 & 1 & 1\\
59 & 3 & 3 & $-1$ & R3 & $-1$ & $+1$ & $+1$ & -- & 2 & 1 & 1\\
83 & 3 & 3 & $-1$ & R3 & $-1$ & $+1$ & $+1$ & -- & 2 & 1 & 1\\
11 & 5 & 5 & $+1$ & R4 & $-1$ & $-1$ & $+1$ & -- & 2 & 1 & 1\\
19 & 5 & 5 & $+1$ & R4 & $-1$ & $-1$ & $+1$ & -- & 2 & 1 & 1\\
59 & 5 & 5 & $+1$ & R4 & $-1$ & $-1$ & $+1$ & -- & 2 & 1 & 1\\
3 & 5 & 5 & $-1$ & R5 & $-1$ & $+1$ & $-1$ & -- & 2 & 1 & 1\\
43 & 5 & 5 & $-1$ & R5 & $-1$ & $+1$ & $-1$ & -- & 2 & 1 & 1\\
67 & 5 & 5 & $-1$ & R5 & $-1$ & $+1$ & $-1$ & -- & 2 & 1 & 1\\
19 & 31 & 15 & $+1$ & R6 & $+1$ & $+1$ & $+1$ & $+1$ & 0 & 3 & 3\\
59 & 31 & 15 & $+1$ & R6 & $+1$ & $+1$ & $+1$ & $+1$ & 0 & 3 & 3\\
11 & 7 & 7 & $+1$ & R6 & $+1$ & $+1$ & $+1$ & $-1$ & 1 & 2 & 2\\
43 & 7 & 7 & $+1$ & R6 & $+1$ & $+1$ & $+1$ & $-1$ & 1 & 2 & 2\\
3 & 7 & 7 & $-1$ & R7 & $+1$ & $-1$ & $-1$ & -- & 2 & 1 & 1\\
19 & 7 & 7 & $-1$ & R7 & $+1$ & $-1$ & $-1$ & -- & 2 & 1 & 1\\
59 & 7 & 7 & $-1$ & R7 & $+1$ & $-1$ & $-1$ & -- & 2 & 1 & 1\\ \bottomrule
\end{tabular}
\caption{Predicted versus computed $2$-rank for $p\equiv3\pmod 8$ and $\ell$ of type B ($\sigma$ is shown when $C'=B'=D'=1$).}\label{tab:B3}
\end{table}

\begin{remark}[Numerical verification]\label{rem:numerics}
All the values in Tables~\ref{tab:A5}, \ref{tab:A3}, \ref{tab:B5} and \ref{tab:B3} were computed with PARI/GP \cite{PARI} independently of the theorems: we computed a fundamental system of units of $k$ (and checked that it agrees with Lemma~\ref{lem:units}, i.e. that the units of Lemma~\ref{lem:units} generate $E_k$ modulo $W_k$), the Hilbert symbols of these units at all primes of $k$ above $\ell$, and deduced $e_\ell$ and $\rk\Cl(K)=t_\ell-1-e_\ell$. Moreover Theorems~\ref{thm:A5}, \ref{thm:A3}, \ref{thm:B5} and \ref{thm:B3} were checked in this way for all primes $\ell<3000$ when $p\in\{3,5\}$, for all $\ell<1500$ when $p\in\{19,29\}$ and for all $\ell<400$ when $p\in\{11,13\}$ (about $1500$ fields $K$), without any exception.
\end{remark}

%======================================================================
\section{Some applications}\label{sec:app}
%======================================================================

\begin{corollary}\label{cor:cyclic}
Let $p\equiv3$ or $5\pmod 8$ be a prime, $d>1$ an odd squarefree integer coprime to $p$, and $K=\QQ(i,\sq2,\sq p,\sq d)$. Then $\Cl_2(K)$ is cyclic if and only if $d=\ell$ is a prime number and one of the following conditions holds:
\begin{enumerate}
\item $p\equiv5\pmod 8$ and $\ell\equiv3\pmod 8$, or ($\ell\equiv7\pmod 8$ and $\leg p\ell=-1$);
\item $p\equiv3\pmod 8$ and $\ell\equiv3\pmod 8$, or $\ell\equiv5\pmod 8$, or ($\ell\equiv7\pmod 8$ and $\leg p\ell=-1$).
\end{enumerate}
In this case $\Cl_2(K)$ is cyclic and non-trivial.
\end{corollary}

\begin{proof}
As $p\equiv3$ or $5\pmod 8$, $h_2(k)=1$ and $\rk\Cl(K)=t_d-1-e_d$ with $0\leq e_d\leq4$. If $d=\ell_1\ell_2\cdots\ell_n$ with $n\geq2$ and the $\ell_i$ prime numbers, then according to Proposition~\ref{prop:td}, $t_d\geq8$, thus $\rk\Cl(K)\geq8-1-4=3$. It follows that if $n\geq2$, $\Cl_2(K)$ is never cyclic. Hence $n=1$, and Theorems~\ref{thm:A5}, \ref{thm:A3}, \ref{thm:B5} and \ref{thm:B3} give the exact conditions that characterize the cyclicity of $\Cl_2(K)$.
\end{proof}

The same argument shows that the $2$-rank of $\Cl_2(K)$ grows linearly with the number of prime divisors of $d$, which leads to infinite $2$-class field towers.

\begin{corollary}\label{cor:tower}
Let $p\equiv3$ or $5\pmod 8$ be a prime, $d>1$ an odd squarefree integer coprime to $p$, and $K=\QQ(i,\sq2,\sq p,\sq d)$. Then
\[
\rk\Cl(K)\geq 4(n_d+m_d)-5 .
\]
In particular, if $n_d+m_d\geq4$ (for instance if $d$ has at least four prime divisors), then $K$ has an infinite $2$-class field tower.
\end{corollary}

\begin{proof}
The inequality follows from \eqref{eq:rank}, Proposition~\ref{prop:td} and $e_d\leq4$. The field $K$ is totally imaginary of degree $16$, so $r_1=0$, $r_2=8$, and $-1\in K$. By the Golod--Shafarevich theorem in the form given by Roquette \cite{Ro67}, $K$ has an infinite $2$-class field tower as soon as $\rk\Cl(K)\geq2+2\sqrt{r_1+r_2+1}=8$. If $n_d+m_d\geq4$, then $\rk\Cl(K)\geq11$.
\end{proof}

\begin{remark}
When $d=\ell$ is prime, Theorems~\ref{thm:A5}--\ref{thm:B3} show that $\rk\Cl(K)\leq7$, so the Golod--Shafarevich criterion never applies, and the question of the length of the $2$-class field tower of $K$ remains open in this case.
\end{remark}

\section*{Use of AI tools}

AI assistants were used for literature search, for checking computations and for editing. All results and proofs were checked by the author, who takes full responsibility for the content.

%======================================================================

\end{document}